\documentclass[11pt,a4paper]{amsart}
\usepackage{graphicx}
\usepackage{indentfirst,csquotes}

\usepackage[a4paper, margin=1in]{geometry}

\usepackage{amssymb,amsthm,amsmath}
\usepackage{xcolor,paralist,hyperref,fancyhdr,etoolbox}
\newtheorem{theorem}{Theorem}[]
\newtheorem{definition}[theorem]{Definition}
\newtheorem{example}[theorem]{Example}
\newtheorem{lemma}[theorem]{Lemma}
\newtheorem{proposition}[theorem]{Proposition}

\theoremstyle{definition}
\newtheorem{remark}[theorem]{Remark}

\hypersetup{ colorlinks=true, linkcolor=black, filecolor=black, urlcolor=black }

\usepackage{lipsum}

\DeclareMathOperator{\id}{id}

\DeclareMathOperator{\tr}{tr}

\DeclareMathOperator{\spann}{span}
\DeclareMathOperator{\ad}{ad}

\DeclareMathOperator{\Ad}{Ad}

\begin{document}
\title{Inspections of Isotropic Curvature \\ in Left Invariant Sprays} 
\author{Aleksi Kovanen}
\date{\today}
\maketitle

\let\thefootnote\relax

\begin{abstract}
The concern of this paper is when a left invariant spray on a Lie group exhibits isotropic curvature. That is, when its Riemann curvature operator is isotropic. We first show that this quality is determined in the Lie algebra of the Lie group. We use this to localize the study to the Lie algebra and from there develop algebraic characterizations of isotropic curvature. For the bi-invariant spray of a Lie group, we give a complete characterization. For the broader case, we use an operator ansatz to build left invariant sprays that may be approached algebraically. This gives us more characterizations and examples of isotropic curvature among the left invariant sprays.
\end{abstract} 

\section{Introduction}
Spray geometry is the geometric study of systems of homogeneous second order differential equations otherwise known as sprays. The study emerges principally from Finsler geometry. There, sprays naturally occur as geodesic systems. It is geometric in the sense that it applies the tools of Finsler geometry. Tools such as connections and curvature operators are analogized or recontextualized to a purely geodesic context independent of the metric. This study is practically significant to Finsler geometry. First and foremost: Spray geometry allows one to study and find results for Finsler geometries on the basis of projective equivalence. This is far more flexible an equivalence than isometry. Second and notably: Spray geometry allows you to detach a result from Finsler geometry. The conclusion can be shown to depend on the geodesics and not on the metric, making it a result of sprays. Third and finally: Spray geometry gives a way to deduce the limits of Finsler geometry's analysis. This is given by the metrizability criteria one can find for a class of sprays (see \cite{1},\cite{2}).

Those Finsler metrics with isotropic flag curvature are of considerable interest by themselves. Their Riemannian brethren are used extensively in Comparison Geometry (see \cite{3}) for example. When you consider the geodesic systems of these metrics, you arrive at the concept of a spray with isotropic curvature (see \cite{4}). In this sense, such sprays generalize such metrics. The study of sprays with isotropic curvature is motivated by the general utility of spray geometry and is merited by the links such sprays find to other problems in geometric analysis and abroad. As it applies to those sprays which are left invariant, this study will be the focus and content of our work here. 

The study of left invariant sprays is a very recent phenomenon, emerging from the work of Ming Xu in 2021 (see \cite{5}). It is a spray that exists on a Lie group and is invariant wrt the left multiplicative action of that Lie group. The concept serves as a staging ground upon which Ming Xu defines a homogeneous spray on the quotient of a Lie group (see \cite{6}). This generalizes the study of homogeneous Finsler geometry to the context of sprays. Homogeneous Finsler geometry considers those metrics that are invariant under some automorphism group action on the manifold and are thus ''homogeneous''. The study of these metrics weaves algebra into geometric analysis by way of Lie theory, creating an interdisciplinary synergy. By broadening the scope from homogeneous Finsler geometry to homogeneous spray geometry, we no longer need to rely on a metric being there and so things become much more flexible and colorful. Our focus will be on the left invariant sprays only. We will take the constructions posed by Ming Xu in his 2021 work and study when such sprays have isotropic curvature.

Our approach will be as so: We know from \cite{5} that the Riemann curvature operator $R_y(v)$ of a left invariant spray $\mathbb{G}$ on $G$ is reducible to the Lie algebra $\mathfrak{g}$ of $G$. We expand this to say that whether $R_y(v)$ is isotropic and thus whether $\mathbb{G}$ has isotropic curvature is wholly determined in $\mathfrak{g}$. This lets us focus our study to $\mathfrak{g}$. From here, we consider the bi-invariant spray $\mathbb{G}_0 = u^i\tilde{U}_i = v^j\tilde{V}_j$ from \cite{5} of a Lie group. This spray is foundational since every $\mathbb{G}$ that is left invariant may be written as $\mathbb{G} = \mathbb{G}_0 - \mathbb{H}^i\frac{\partial}{\partial u^i}$. For this spray, we prove:
\begin{enumerate}
\item[] 
\item[] \textbf{Theorem A}: $\mathbb{G}_0$ on $G$ has isotropic curvature iff $\mathfrak{g} = T_eG$ is st $[y,[y,v]] \in \spann(y,v)$ for all $y,v \in \mathfrak{g}$. (See Theorem 35.)
\item[] 
\end{enumerate}
Next we consider the left invariant sprays. In \cite{5} it was shown that $\mathbb{H}^i$ is left invariant and thus determined by its evaluation on $\mathfrak{g}$. We suppose that this evaluation is given by a bilinear operator $\star$ on $\mathfrak{g}$, making what we call the ''operator ansatz''. This gives us left invariant sprays that are accessible with algebra. We first suppose that $\mathfrak{g}$ is abelian and that $(\mathfrak{g},\star,h)$ composes a metrized commutative algebra wrt a metric $h$ on $\mathfrak{g}$. We then prove the following:
\begin{enumerate}
\item[] 
\item[] \textbf{Theorem B}: A left invariant spray $\mathbb{G}$ induced by the metrized commutative algebra $(\mathfrak{g},\star,h)$ through the operator ansatz has isotropic curvature if the sectional nonassociativity of $(\mathfrak{g},\star,h)$ is constant. (See Theorem 67.)
\item[] 
\end{enumerate}
This directly mirrors how the geodesic spray of a Riemannian metric with constant sectional curvature must have isotropic curvature. Next we suppose that $\mathfrak{g}$ has nontrivial bracket and that $(\mathfrak{g},[\cdot,\cdot]_\mathfrak{g},\star)$ composes a (noncommutative) Poisson algebra. We then prove the following:
\begin{enumerate}
\item[] 
\item[] \textbf{Theorem C}: A left invariant spray $\mathbb{G}$ induced by the Poisson algebra $(\mathfrak{g},[\cdot,\cdot]_\mathfrak{g},\star)$ through the operator ansatz has isotropic curvature iff one has $[y,[y,v]_\star]_\star - [y,[y,v]_\mathfrak{g}]_\mathfrak{g} \in \spann(y,v)$ and $[v,[y,[y,v]_\star]_\star]_\mathfrak{g} - [y,[v,[y,v]_\star]_\star]_\mathfrak{g} = 0$ for all $y,v \in \mathfrak{g}$. (See Theorem 77.)
\item[] 
\item[] \textbf{Theorem D}: A left invariant spray $\mathbb{G}$ induced by the Poisson algebra $(\mathfrak{g},[\cdot,\cdot]_\mathfrak{g},\star)$ through the operator ansatz has isotropic curvature iff $[y,[y,v]_\star]_\star \in \spann(y,v)$ and $[y,[y,v]_\mathfrak{g}]_\mathfrak{g} \in \spann(y,v)$ for all $y,v \in \mathfrak{g}$. (See Theorem 78.)
\item[] 
\end{enumerate}
Our presentation will be as so: In Section 2, we cover the preliminaries on spray geometry. In Section 3, we cover the preliminaries on left invariant sprays. In Section 4, we cover our contributions and results. There we prove all of the theorems above and discuss their surroundings, with related results and examples abound.

\subsection*{AI Disclosure:} The research work behind this paper employed a ChatGPT version 5.6 auxiliary. This auxiliary was used for information gathering and constructing some examples. The writing and results of this dissertation are wholly due to the author.

\section{Spray Geometry Preliminaries} 
We begin here with the necessary preliminaries concerning sprays. Elaborations and proofs of this content can be found in \cite{7}. 

\subsection{Spray Manifolds}
We define a spray and its geodesics as so:

\begin{definition}
Suppose $M$ is a smooth manifold. A ''spray'' $\mathbb{G}$ on $M$ is a smooth vector field on $TM_0 = TM - 0$ st in standard local coordinates $(x,y) := (x^i,y^i)$ on $TM$ it takes the form:
\begin{equation}
\mathbb{G} = y^i\frac{\partial}{\partial x^i} - 2G^i(x,y)\frac{\partial}{\partial y^i}
\end{equation}
Where $G^i(x,y)$ are local functions on $TM_0$ satisfying:
\begin{equation}
G^i(x,\lambda y) = \lambda^2G^i(x,y) \ \ \ \text{for} \ \ \ \lambda > 0
\end{equation}
That is, they are second degree positively homogeneous. These $G^i$'s are called the ''spray coefficients'' of spray $\mathbb{G}$. The pairing $(M,\mathbb{G})$ is referred to as a ''spray manifold'' or, in some literature, a ''spray space''. 
\end{definition}

\begin{definition}
Suppose $c(t)$ is regular st $\dot{c}(t) \neq 0$ for any $t$. Such a curve $c(t)$ on $M$ is said to be ''geodesic'' wrt $\mathbb{G}$ if its lift $(c(t),\dot{c}(t))$ to $TM_0$ is an integral curve of $\mathbb{G}$. In other words:
\begin{equation}
\ddot{c}^i(t) + 2G^i(c(t),\dot{c}(t)) = 0
\end{equation}
\end{definition}

\subsection{The Berwald Connection of a Spray Manifold} We define a connection on a smooth manifold as so:

\begin{definition}
A ''connection'' $\nabla$ on $M$ is a family of maps:
\begin{equation}
\nabla := \lbrace \nabla^y : T_xM \times C^\infty(TM) \rightarrow T_xM \ \ \vert \ \ y \in T_xM_0 = T_xM - 0 \ , \ x \in M \rbrace
\end{equation}
For which one has the following properties:
\begin{equation*}
\begin{matrix}
(a) & : & \nabla_u^{\lambda y} V = \nabla_u^yV && (b) & : & \nabla_u^y(fV) = u(f)V + f\nabla_u^yV 
\\
(c) & : & \nabla_u^y(U + V) = \nabla_u^y(U) + \nabla_u^y(V) && (d) & : & \nabla_{fu}^yV = f\nabla_u^yV
\\
(e) & : & \nabla_{u+v}^yV = \nabla_u^yV + \nabla_v^yV && (f) & : & \nabla_U^YV - \nabla_V^YU = [U,V]
\end{matrix}
\end{equation*}
Where $\lambda > 0$, $u,v \in T_xM$ and $Y,U,V \in C^\infty(TM)$ and $f \in C^\infty(M)$. 

Also: $\nabla_U^YV \in C^\infty(TM)$ if $Y \neq 0$ anywhere.
\end{definition}

When put into coordinates $(x^i)$, a connection $\nabla$ is defined by its covariation on the basis vectors $\lbrace \frac{\partial}{\partial x^i} \rbrace$. This is articulated using the Christoffel coefficients $\Gamma_{jk}^i(x,y)$ as so: 
\begin{equation}
\nabla_{\frac{\partial}{\partial x^j}\vert_x}^y \frac{\partial}{\partial x^k}\vert_x = \Gamma_{jk}^i(x,y)\frac{\partial}{\partial x^i}\vert_x
\end{equation}
This entails the general formula:
\begin{equation}
\nabla_u^yV = (u(V^i)(x) + V^j(x)\Gamma_{jk}^i(x,y)u^k)\frac{\partial}{\partial x^i}\vert_x
\end{equation}
Using (f) and the commutativity of $\lbrace \frac{\partial}{\partial x^i} \rbrace$ gives $\Gamma_{jk}^i(x,y) = \Gamma_{kj}^i(x,y)$ and so the connection $\nabla$ is said to be ''torsion free''. Every spray manifold canonically has such a connection:

\begin{definition}
Take $(M,\mathbb{G})$ where $\mathbb{G} = y^i\frac{\partial}{\partial x^i} - 2G^i(x,y)\frac{\partial}{\partial y^i}$. Construct a connection $\nabla$ on $M$ by defining $\Gamma_{jk}^i(x,y) = G_{y^jy^k}^i(x,y)$ to be its Christoffel coefficients. This connection is called the ''Berwald connection'' of the spray $\mathbb{G}$. 
\end{definition}

\begin{remark}
Notice that by homogeneity: $G^i(x,y) = \frac{1}{2}\Gamma_{jk}^i(x,y)y^jy^k$.
\end{remark}

\begin{definition}
 We say that $\mathbb{G}$ is ''affine'' when $G^i$ is quadratic wrt $y$. That is, when $\Gamma_{jk}^i(x,y)$ is independent of $y$ and thus $\Gamma_{jk}^i(x,y) := \Gamma_{jk}^i(x)$.
\end{definition}

The Berwald connection of a spray contracts to give the ''$N$ connection'' as so:

\begin{definition}
The Berwald connection $\nabla$ defines $\nabla^y : T_x \times C^\infty(TM) \rightarrow T_xM$ which contracts to $D_y = \nabla_y^y : C^\infty(TM) \rightarrow T_xM$. This defines the $N$ connection of a spray. In coordinates, this takes the form: $D_yV = (dV_x^i(y) + V^j(x)y^k\Gamma_{jk}^i(x,y))\frac{\partial}{\partial x^i}\vert_x$
\end{definition}

\subsection{The Jacobi Endomorphism}
Recall the Jacobi equations and Jacobi endomorphism from Riemannian geometric analysis. We will be emulating them in the context of sprays. To begin, take a variation of geodesics on a spray as so:

\begin{definition}
For a given spray manifold $(M,\mathbb{G})$ and a curve $c(t)$ on $M$ geodesic wrt $\mathbb{G}$, a ''geodesic variation'' is a smooth map $H(u,t) : (-\varepsilon,\varepsilon) \times [a,b] \rightarrow M$ for some $\varepsilon > 0$ defined in such a way that $c_u(\cdot) = H(u,\cdot)$ is a geodesic wrt $\mathbb{G}$ per each $u$ and $c_0 = c$. 
\end{definition}

In the same sort of way, from this variation we have the Jacobi vector field as so:

\begin{definition}
Given a geodesic variation $H(u,t)$ on $(M,\mathbb{G})$ wrt geodesic $c(t)$, the infinitesimal and lateral variation of $H$ along $c$ produces a vector field $J(t) := \frac{\partial H}{\partial u}(0,t)$. This is the ''Jacobi vector field'' along $c$.
\end{definition}

And again, just as in Riemannian geometry, we have the following theorem for Jacobi vector fields wherein they are solutions to the Jacobi equations:

\begin{proposition}
Take a spray manifold $(M,\mathbb{G})$, a geodesic $c(t)$ on $M$, its geodesic variation $H(u,t)$ and the corresponding Jacobi vector field $J(t)$ along $c$. There is a family of linear transformations $R_y : T_xM \rightarrow T_xM$ for $y \in T_xM_0 = T_xM - 0$ st $J(t)$ satisfies the equation:
\begin{equation}
D_{\dot{c}}D_{\dot{c}}J(t) + R_{\dot{c}(t)}(J(t)) = 0
\end{equation}
This is called the ''Jacobi equation''. The transformations $R_y$ defined above are called the ''Riemann curvature operator'' for $(M,\mathbb{G})$.
\end{proposition}

\subsection{The Riemann Curvature Operator}
It is through the Riemann curvature operator that comes about from the Jacobi equations of Proposition 10 that we obtain the notion of Riemann curvature for a spray manifold. Explicitly, the operator $R_y : T_xM \rightarrow T_xM$ is a linear map for $y \neq 0$ of the form $R_y(v) = R_k^i(y)v^ke_i$.  For a spray manifold $(M,\mathbb{G})$, the matrix $[R_k^i(y)]_{i,k}$ of the operator $R_y$ can be deduced directly from the spray coefficients $G^i$ of the spray $\mathbb{G}$ by way of the pde:
\begin{equation}
R_k^i = 2G_{x^k}^i - G_{x^jy^k}^iy^j + 2G^jG_{y^jy^k}^i - G_{y^j}^iG_{y^k}^j
\end{equation}
By the homogeneity of the $G^i$'s, one can see that $R_y(y) \equiv 0$ and that $R_k^i(y)$ is second degree positively homogeneous wrt $y$. In terms of the Christoffel coefficients $\Gamma_{jk}^i$ of the Berwald connection $\nabla$ associated to $\mathbb{G}$, the matrix can be equivalently deduced by way of the pde:
\begin{equation}
R_k^i = (\Gamma_{jl,x^k}^i - \Gamma_{jk,x^l}^i + \Gamma_{ks}^i\Gamma_{jl}^s - \Gamma_{jk}^s\Gamma_{ls}^i)y^jy^l
\end{equation}
Notice that this expression is identical to what you would get from the Riemann curvature tensor of a Riemannian manifold. However, because such a manifold's spray is affine, the Christoffel coefficients are functions of $x$ whereas the Christoffel coefficients above are functions of $(x,y)$. 

Just as we use the operator $R_y$ to define Riemann curvature for a spray, we can also use it to define Ricci curvature as so:

\begin{definition}
Given a spray manifold $(M,\mathbb{G})$ with Riemann curvature operator $R_y(v) = R_k^i(y)v^ke_i$, the ''Ricci curvature'' $\text{Ric}(y)$ is defined by taking the trace of $R_y$, that is: $\text{Ric}(y) = \tr(R_y) = R_m^m(y)$. The function $R(y) = \frac{1}{n-1}\text{Ric}(y)$ is called the ''Ricci scalar''.
\end{definition}

\subsection{Scalar and Isotropic Curvature}
We begin with the definitions of scalar and isotropic curvature for a spray:

\begin{definition}
An operator of the form $B_y(v) = B_k^i(y)v^ke_i$ is said to be ''scalar'' if $B_k^i$ is of the form $B_k^i = B\delta_k^i - \tau_ky^i$ where $\tau_k(x,y)$ is some function st $\tau_ky^k = B = \frac{1}{n-1}\tr(B_y)$. A spray is said to have ''scalar curvature'' if its Riemann curvature operator $R_y(v)$ is scalar.
\end{definition}

\begin{definition}
An operator of the form $B_y(v) = B_k^i(y)v^ke_i$ is said to be ''isotropic'' if it is ''scalar'' and $\tau_k = \frac{1}{2}B_{y^k}$. A spray is said to have ''isotropic curvature'' if its Riemann curvature operator $R_y(v)$ is isotropic.
\end{definition}

\begin{remark}
Consider $R_y(v)$ in the isotropic case. Here we have $R_y(v) = R_k^i(y)v^ke_i = R(y)v^ie_i - \frac{1}{2}(R_{y^k}(y) \cdot v^k)y^ie_i$. Since $R_k^i(y)$ is second degree positively homogeneous wrt $y$, so must $R(y)$, and so one can write $R_{y^k}(y) \cdot y^k = 2R(y)$. As a result: $R_y(v) = \frac{1}{2}(R_{y^k}(y) \cdot y^k)v^ie_i - \frac{1}{2}(R_{y^k}(y) \cdot v^k)y^ie_i$. Defining: $\vec{v} = v^ie_i$, $\vec{y} = y^ie_i$ and $a(y,v) = -\frac{1}{2}R_{y^k}(y) \cdot v^k$ gives $R_y(v) = a(y,v)y - a(y,y)v$ as the canonical form of the curvature operator in the isotropic case. Keep this form in mind, as it will become very relevant in this paper's work.
\end{remark}

\section{Left Invariant Spray Preliminaries}
When discussing left invariant sprays, we will assume that the manifold is a Lie group $G$. We will also assume that $G$ is connected. This section is concerned with setting up the infrastructure needed for our contributions. See \cite{5} for where it was originally posed.

\subsection{Lifts and Invariant Frames} First, let us consider the notion of lifting for a vector field on $M$:

\begin{definition}
Take some vector field $V$ on $M$ which in coordinates $(x^i)$ takes the form $V\vert_x = a^i(x)\frac{\partial}{\partial x^i}$. The ''lift'' $\tilde{V}$ of $V$ is a vector field on $TM$ which in coordinates $(x^i,y^i)$ takes form $\tilde{V}\vert_{(x,y)} = a^i(x)\frac{\partial}{\partial x^i} + a_{x^j}^i(x)y^j\frac{\partial}{\partial y^i}$. 
\end{definition}

This lift is accomplished by the following means. Take $V$ on $M$. About any $x \in M$, the field $V$ generates a local flow $\rho_t$ of diffeomorphisms. This entails another flow $\tilde{\rho}_t = (\rho_t)_*$ on $TM$ whose infinitesimal generator $\tilde{V} = \frac{d}{dt}\tilde{\rho}_t\vert_{t=0}$ gives the desired lift on $V$. This entire construction is done locally, but using the coordinate transfer rules, which on $TM$ are:
\begin{equation}
\frac{\partial}{\partial\tilde{x}^i} = \frac{\partial x^j}{\partial\tilde{x}^i}\frac{\partial}{\partial x^j} + \tilde{y}^j\frac{\partial^2x^k}{\partial\tilde{x}^i\partial\tilde{x}^j}\frac{\partial}{\partial y^k} \ \ , \ \ \tilde{y}^i = y^j\frac{\partial\tilde{x}^i}{\partial x^j} \ \ , \ \ \frac{\partial}{\partial\tilde{y}^i} = \frac{\partial x^j}{\partial\tilde{x}^i}\frac{\partial}{\partial y^j}
\end{equation}
One can expand it to become a global notion on the manifold. 

There are a few basic qualities of the lifting process that are worth taking note of right now. First is how the lifting process handles frames. Recall that a local frame $\lbrace U_i \rbrace$ on an open subset $U$ of $M$ is a collection of vector fields that gives a basis $\lbrace U_i\vert_x \rbrace$ on each $T_xM$ of $x \in U$. For $y \in T_xM$, one writes $y = u^iU_i\vert_x$. Wrt these coordinates, the local frame $\lbrace U_i \rbrace$ on $U$ of $M$ lifts to the local frame $\lbrace \tilde{U}_i,\frac{\partial}{\partial u^i} \rbrace$ on $TU$ of $TM$. Wrt this frame, if $V = a^iU_i$ then one writes $\tilde{V} = a^i\tilde{U}_i + u^ja^iU_j\frac{\partial}{\partial u^i}$. Second is how the lifting process interacts with diffeomorphisms on the manifold. Take $\varphi : M \rightarrow M$ to be such a map. One then has the vector fields $V$ and $\varphi_*V$ on $M$. The map $\varphi$ lifts to $\tilde{\varphi} : TM \rightarrow TM$. Wrt this lift, we have $\tilde{\varphi}_*\tilde{V} = \widetilde{\varphi_*V}$. Notice that if $V$ is $\varphi$ invariant then $\tilde{V}$ is $\tilde{\varphi}$ invariant. Last is how the lifting process interacts with the Lie bracket on $M$'s vector fields. This is shown by the relation $\widetilde{[U,V]} = [\tilde{U},\tilde{V}]$. Notice that if $U$ and $V$ commute then $\tilde{U}$ and $\tilde{V}$ do as well.

The above equips us to now approach the concept of the invariant frame as so:

\begin{definition}
Take $G$ to be a Lie group with Lie algebra $\mathfrak{g} = T_eG$. Fix a basis $\lbrace e_i \rbrace$ on $T_eG$. We define the ''left invariant frame'' $\lbrace U_i \rbrace$ on $G$ by evaluating $U_i\vert_g := (L_g)_*(e_i)$ for $g \in G$. We define the ''right invariant frame'' $\lbrace V_i \rbrace$ on $G$ by evaluating $V_i\vert_g := (R_g)_*(e_i)$. For a $y \in T_gG$, wrt $\lbrace U_i \rbrace$ one writes $y = u^iU_i\vert_g$ and wrt $\lbrace V_i \rbrace$ one writes $y = v^iV_i\vert_g$. We get the left invariant frame $\lbrace \tilde{U}_i,\frac{\partial}{\partial u^i} \rbrace$ and right invariant frame $\lbrace \tilde{V}_i,\frac{\partial}{\partial v^i} \rbrace$ on $TG$ by lifting the left and right invariant frames on $G$ respectively as before.
\end{definition}

Choosing a basis $\lbrace e_i \rbrace$ on $\mathfrak{g}$ determines structure constants $c_{ij}^k$ wrt which one has $[e_i,e_j] = c_{ij}^ke_k$. The left and right invariant frames on $G$ and $TG$ satisfy the following relations:
\begin{equation*}
\begin{matrix}
[U_i,U_j] = c_{ij}^kU_k \ \ \ , \ \ \  [V_i,V_j] = -c_{ij}^kV_k \ \ \ , \ \ \  [U_i,V_j] = 0
\\
[\tilde{U}_i,\tilde{U}_j] = c_{ij}^k\tilde{U}_k \ \ \ , \ \ \   [\tilde{V}_i,\tilde{V}_j] = -c_{ij}^k\tilde{V}_k \ \ \ , \ \ \  [\tilde{U}_i,\tilde{V}_j] = 0
\\
\tilde{U}_iv^j = 0 \ \ \ , \ \ \   [\tilde{U}_i,\frac{\partial}{\partial v^j}] = 0 \ \ \ , \ \ \  \tilde{V}_iu^j = 0 \ \ \ , \ \ \   [\tilde{V}_i,\frac{\partial}{\partial u^j}] = 0
\end{matrix}
\end{equation*}
Recall the conjugation map $A_g(h) = ghg^{-1}$. Define $\Ad(g) = (dA_g)_e : \mathfrak{g} \rightarrow \mathfrak{g}$. One then has the coefficients $\phi_i^j$ and $\psi_i^j$ granted by $\Ad(g)e_i = \phi_i^je_j$ and $\Ad(g^{-1})e_i = \psi_i^je_j$. As a result: $U_i\vert_g = (L_g)_*(e_i) = (R_g)_*(R_{g^{-1}})_*(L_g)_*(e_i) = (R_g)_*(\Ad(g)e_i) = \phi_i^j(R_g)_*(e_j) = \phi_i^jV_j\vert_g$, giving the relations:
\begin{equation*}
U_i = \phi_i^jV_j \ \ , \ \ u^i = \psi_j^iv^j \ \ , \ \ \frac{\partial}{\partial u^i} = \phi_i^j\frac{\partial}{\partial v^j}
\end{equation*}
Between the left and right invariant frames on $G$. 

Now with this structure established, we can derive the following proposition:

\begin{proposition}
At each point of $G$, we have the following identities:
\begin{equation*}
\phi_l^jV_j\phi_i^k = c_{li}^j\phi_j^k \ \ \ , \ \ \ \tilde{U}_i = \phi_i^j\tilde{V}_j + c_{pi}^qu^p\frac{\partial}{\partial u^q} \ \ \ , \ \ \ \tilde{U}_iu^j = c_{li}^ju^l \ \ \ , \ \ \ [\tilde{U}_i,\frac{\partial}{\partial u^l}] = c_{il}^p\frac{\partial}{\partial u^p}
\end{equation*}
\end{proposition}

These will be used in the constructions of the subsequent parts.

\begin{proof}
Consider the identity: $\phi_l^jV_j \phi_i^k = c_{li}^j\phi_j^k$. First observe that $V_j\phi_i^ke_k = V_j(\phi_i^ke_k) = V_j(\Ad(g)e_i)$. Wrt the map $g \mapsto \Ad(g)e_i$, we have $V_j(\Ad(g)e_i) = \frac{d}{dt}\Ad(\exp(te_j)g)e_i\vert_{t = 0} = \frac{d}{dt}\Ad(\exp(te_j))\Ad(g)e_i\vert_{t = 0} = \ad_{e_j}(\Ad(g)e_i) = [e_j,\Ad(g)e_i]$. As a result of this, we then have: $\phi_l^jV_j\phi_i^ke_k = [\phi_l^je_j,\Ad(g)e_i] = [\Ad(g)e_l,\Ad(g)e_i] = \Ad(g)[e_l,e_i] = c_{li}^j\Ad(g)e_j = c_{li}^j\phi_j^ke_k$. Comparing the two coefficients gives the desired identity.

Now consider the identity: $\tilde{U}_i = \phi_i^j\tilde{V}_j + c_{pi}^qu^p\frac{\partial}{\partial u^q}$. We established earlier that we can express $U_i$ in terms of $\lbrace V_i \rbrace$ by taking $U_i = \phi_i^jV_j$. Lifting this then gives $\tilde{U}_i = \phi_i^j\tilde{V}_j + v^jV_j\phi_i^k\frac{\partial}{\partial v^k}$. From before, we have $u^i = \psi_j^iv^j$ and $v^j = \phi_p^ju^p$ making $v^jV_j\phi_i^k = u^p\phi_p^jV_j\phi_i^k = u^pc_{pi}^j\phi_j^k$ by the first identity of this proposition. Further recall that $\phi_j^k\frac{\partial}{\partial v^k} = \frac{\partial}{\partial u^j}$, and so we may conclude that: $\tilde{U}_i = \phi_i^j\tilde{V}_j + u^pc_{pi}^j\frac{\partial}{\partial u^j}$ or in the desired form: $\tilde{U}_i = \phi_i^j\tilde{V}_j + c_{pi}^qu^p\frac{\partial}{\partial u^q}$.

Next consider the identity: $\tilde{U}_iu^j = c_{li}^ju^l$. By applying the form of $\tilde{U}_i$ given by the second identity in this proposition, we find that $\tilde{U}_iu^j = \phi_i^k\tilde{V}_ku^j + c_{pi}^qu^p\delta_q^j = \phi_i^k \cdot 0 + c_{pi}^ju^p = c_{li}^ju^l$.

Lastly consider the identity: $[\tilde{U}_i,\frac{\partial}{\partial u^l}] = c_{il}^p\frac{\partial}{\partial u^p}$. By again applying the form of $\tilde{U}_i$ from the second identity in this proposition, we find that $[\tilde{U}_i,\frac{\partial}{\partial u^l}] = [\phi_i^j\tilde{V}_j + c_{qi}^pu^q\frac{\partial}{\partial u^p},\frac{\partial}{\partial u^l}] = 0 + [c_{qi}^pu^q\frac{\partial}{\partial u^p},\frac{\partial}{\partial u^l}]$. Wrt some $f$ one has:
\begin{equation*}
\begin{matrix}
[c_{qi}^pu^q\frac{\partial}{\partial u^p},\frac{\partial}{\partial u^l}](f) && = && c_{qi}^pu^q\frac{\partial}{\partial u^p}(\frac{\partial}{\partial u^l}f) - \frac{\partial}{\partial u^l}(c_{qi}^pu^q\frac{\partial}{\partial u^p}f)
\\
&& = && c_{qi}^pu^qf_{u^pu^l} - c_{qi}^p\delta_l^qf_{u^p} - c_{qi}^pu^qf_{u^lu^p}
\\
&& = && -c_{li}^pf_{u^p} && = && c_{il}^pf_{u^p}
\end{matrix}
\end{equation*} 
And so $[c_{qi}^pu^q\frac{\partial}{\partial u^p},\frac{\partial}{\partial u^l}] = c_{il}^p\frac{\partial}{\partial u^p}$.
\end{proof}

\subsection{Invariant Sprays on a Lie Group}
Now we go about constructing invariant sprays on a Lie group. Let's begin with some definitions:

\begin{definition}
Take a spray $\mathbb{G}$ on $G$. It is said to be ''left invariant'' if $(\tilde{L}_g)_*\mathbb{G} = \mathbb{G}$ or equivalently if $[\tilde{V}_i,\mathbb{G}] = 0$ for all $g \in G$ and each $i$. It is said to be ''right invariant'' if $(\tilde{R}_g)_*\mathbb{G} = \mathbb{G}$ or equivalently if $[\tilde{U}_i,\mathbb{G}] = 0$ for all $g \in G$ and each $i$. It is said to be ''bi-invariant'' if it is both left invariant and right invariant. 
\end{definition}

Every Lie group $G$ has a canonical bi-invariant spray given by $\mathbb{G}_0 = u^i\tilde{U}_i$. This is the spray that we are referring to whenever we say ''the bi-invariant spray'' of $G$. Its existence is granted by the following proposition:

\begin{proposition}
$\mathbb{G}_0 = u^i\tilde{U}_i = v^i\tilde{V}_i$ on $TG_0$ is a bi-invariant (affine) spray on $G$.
\end{proposition}

\begin{proof}
First to show that $\mathbb{G}_0$ is an affine spray. Take some coordinates $(x^i,y^i)$ on $TG$. Recall that $U_i = A_i^j\frac{\partial}{\partial x^j}$ and thus $\tilde{U}_i = A_i^j\frac{\partial}{\partial x^j} + y^jA_{i,x^j}^k\frac{\partial}{\partial y^k}$. Denote $(B_i^j) = (A_i^j)^{-1}$. One can then write: $\mathbb{G}_0 = u^i\tilde{U}_i = u^iA_i^j\frac{\partial}{\partial x^j} + u^iy^jA_{i,x^j}^k\frac{\partial}{\partial y^k} = y^j\frac{\partial}{\partial x^j} + y^ly^j(B_l^iA_{i,x^j}^k)\frac{\partial}{\partial y^k}$. It then follows that $\mathbb{G}_0$'s spray coefficients are given by $G^k(x,y) = -\frac{1}{2}(B_l^iA_{i,x^j}^k)(x)y^jy^l$ which implies that $\mathbb{G}_0$ is affine. 

Next to show that $u^i\tilde{U}_i = v^i\tilde{V}_i$. By the results of Subsection 3.1, we have that: $u^i\tilde{U}_i = u^i\phi_i^j\tilde{V}_j + u^iu^pc_{pi}^q\frac{\partial}{\partial u^q} = v^j\tilde{V}_j + u^iu^pc_{pi}^q\frac{\partial}{\partial u^q} = v^j\tilde{V}_j$ where the term $u^iu^pc_{pi}^q$ cancels as the expression is summed over $i,j,p,q$ and $c_{pi}^q = -c_{ip}^q$. 

Now we know that $\mathbb{G}_0 = u^i\tilde{U}_i = v^j\tilde{V}_j$. Per each $i$, one has $[\tilde{U}_i,\mathbb{G}_0] = [\tilde{U}_i,v^j\tilde{V}_j] = \tilde{U}_i(v^j)\tilde{V}_j + v^j[\tilde{U}_i,\tilde{V}_j] = 0 + 0 = 0$ and likewise $[\tilde{V}_j,\mathbb{G}_0] = [\tilde{V}_j,u^i\tilde{U}_i] = \tilde{V}_j(u^i)\tilde{U}_i + u^i[\tilde{V}^j,\tilde{U}_i] = 0 + 0 = 0$. This demonstrates that $\mathbb{G}_0$ is bi-invariant, as desired.
\end{proof}

With $\mathbb{G}_0$, we can characterize all left invariant sprays $\mathbb{G}$ on $G$ as so:

\begin{proposition}
A spray $\mathbb{G}$ on $G$ is left invariant iff it is of the form $\mathbb{G} = \mathbb{G}_0 - \mathbb{H}^i\frac{\partial}{\partial u^i}$ where $\mathbb{H}^i(g,u) : TG_0 \rightarrow \mathbb{R}$ is left invariant and second degree positively homogeneous wrt $u$.
\end{proposition}

This is straightforward to see. Suppose $\mathbb{G}$ is left invariant. Then $\mathbb{H} := \mathbb{G}_0 - \mathbb{G}$ is left invariant and of the form $\mathbb{H} = \mathbb{H}^i\frac{\partial}{\partial u^i}$. Clearly each $\mathbb{H}^i$ is homogeneous in the desired fashion and left invariant as a result of $\mathbb{H}$'s left invariance. 

\begin{remark}
Take the expression for a left invariant spray $\mathbb{G} = \mathbb{G}_0 - \mathbb{H}^i\frac{\partial}{\partial u^i}$ wrt to the left invariant frame $\lbrace \tilde{U}_i, \frac{\partial}{\partial u^i} \rbrace$. Compare it to the expression for a regular spray $\mathbb{G} = y^i\frac{\partial}{\partial x^i} - 2G^i\frac{\partial}{\partial y^i}$ wrt the frame $\lbrace \frac{\partial}{\partial x^i},\frac{\partial}{\partial y^i} \rbrace$. See that the bi-invariant $\mathbb{G}_0$ serves a role similar to that of the flat spray $y^i\frac{\partial}{\partial x^i}$ and that the $\mathbb{H}^i$ take on the role of the spray coefficients $G^i$. 
\end{remark}

\subsection{Left Invariant Riemann Curvature}
Here we present the construction of the Riemann curvature operator for a left invariant spray alongside its characterization within the Lie algebra of the Lie group. First we need some pertinent details from spray geometry.

Take a manifold $M$ equipped with a spray $\mathbb{G}$ whose spray coefficients are $G^i(x,y)$. Recall that when defining the Berwald connection $\nabla$ of $\mathbb{G}$, we evaluated the Christoffel coefficients with $\Gamma_{jk}^i = G_{y^jy^k}^i$. An intermediate step we could have done was evaluate $N_j^i = G_{y^j}^i$ and then take $\Gamma_{jk}^i = N_{j,y^k}^i$. These $N_j^i$ are called the ''connection coefficients'' of the spray. They pertain to the $N$ connection defined in Definition 7, where $N_j^i = y^k\Gamma_{jk}^i$. Now, these connection coefficients are used to define the following:

\begin{definition}
The tangent bundle $TTM_0$ has two distributions. The first is the ''vertical tangent bundle'' given by $VTM_0 = \spann \lbrace \frac{\partial}{\partial y^i} \rbrace$. The second is the ''horizontal tangent bundle'' given by $HTM_0 = \spann \lbrace \frac{\delta}{\delta x^i} \rbrace$ where $\frac{\delta}{\delta x^i}$ is defined wrt $\mathbb{G}$ by way of $\frac{\delta}{\delta x^i} = \frac{\partial}{\partial x^i} - N_i^j\frac{\partial}{\partial y^i}$. These distributions have the special property that $TTM_0 = HTM_0 \oplus VTM_0$. 
\end{definition}

\begin{remark}
A section of $VTM_0$ we should all be familiar with is the vertical radial field $\mathbb{Y} = y^i\frac{\partial}{\partial y^i}$. One can construe $\mathbb{G}$ in a similar way by writing $\mathbb{G} = y^i\frac{\delta}{\delta x^i}$. In this sense, $\mathbb{G}$ is a horizontal vector field and thus a section of $HTM_0$.
\end{remark}

\begin{definition}
The ''horizontal lift'' of a vector field $V = a^i(x)\frac{\partial}{\partial x^i}$ is given by $\tilde{V}^H = a^i(x)\frac{\delta}{\delta x^i}$.
\end{definition}

Now, recall that $R_y(a^k\frac{\partial}{\partial x^k}) = a^kR_k^i(y)\frac{\partial}{\partial x^i}$. If we know the $R_k^i$'s then we know $R_y$. We can get the $R_k^i$'s using the horizontal and vertical tangent bundles by evaluating the relation $[\mathbb{G},\frac{\delta}{\delta x^k}] = R_k^i\frac{\partial}{\partial y^i} \ \text{mod} \ HTM_0$. We use this to compose the Riemann curvature operator of a left invariant spray as so: Take a left invariant frame $\lbrace \tilde{U}_i,\frac{\partial}{\partial u^i} \rbrace$ and a left invariant spray $\mathbb{G} = \mathbb{G}_0 - \mathbb{H}^i\frac{\partial}{\partial u^i}$ on the Lie group $G$. Notice that $HTG_0$ is spanned by the horizontal lifts $\tilde{U}_q^H$. So, we just need to evaluate $[\mathbb{G},\tilde{U}_q^H]$ modulo $HTG_0$ to get the coefficients for $R_y$. The explicit form of $\tilde{U}_q^H$ is shown by the following lemma:

\begin{lemma}
The horizontal lift of $U_q$ is given by $\tilde{U}_q^H = \tilde{U}_q - (\frac{1}{2}\mathbb{H}_{u^q}^i - \frac{1}{2}u^jc_{qj}^i)\frac{\partial}{\partial u^i}$. 
\end{lemma}

\begin{proof}
Let $(x^i,y^i)$ be the local coordinates on $TG$ with $U_q = A_q^j\frac{\partial}{\partial x^j}$ and $u^i = y^jB_j^i$ where $(B_i^j) = (A_i^j)^{-1}$ as before. Expand the expression for the left invariant spray $\mathbb{G} = \mathbb{G}_0 - \mathbb{H}^i\frac{\partial}{\partial u^i}$ into $\mathbb{G} = u^i\tilde{U}_i - \mathbb{H}^i\frac{\partial}{\partial u^i} = u^i(A_i^j\frac{\partial}{\partial x^j} + y^jA_{i,x^j}^k\frac{\partial}{\partial y^k}) - A_j^k\mathbb{H}^j\frac{\partial}{\partial y^k} = y^j\frac{\partial}{\partial x^j} - (A_i^k\mathbb{H}^i - u^iy^jA_{i,x^j}^k)\frac{\partial}{\partial y^k}$. This then means that $\mathbb{G}$'s spray coefficients take the form $G^k = \frac{1}{2}A_i^k\mathbb{H}^i - \frac{1}{2}u^iy^lA_{i,x^l}^k$. As a result, the connection coefficients take the form $N_j^k = G_{y^j}^k = \frac{1}{2}A_i^k\mathbb{H}_{y^j}^i - \frac{1}{2}u^iA_{i,x^j}^k - \frac{1}{2}B_j^iy^lA_{i,x^l}^k$. Using this, we then have the following deductions:
\begin{equation*}
\begin{matrix}
\tilde{U}_q^H && = && A_q^j\frac{\delta}{\delta x^j}
\\
&& = && A_q^j\frac{\partial}{\partial x^j} - A_q^jN_j^k\frac{\partial}{\partial y^k}
\\
&& = && \tilde{U}_q - y^jA_{q,x^j}^l\frac{\partial}{\partial y^l} - \frac{1}{2}A_q^jA_i^k\mathbb{H}_{y^j}^i\frac{\partial}{\partial y^k} + \frac{1}{2}u^iA_q^jA_{i,x^j}^k\frac{\partial}{\partial y^k} + \frac{1}{2}y^lA_{q,x^l}^k\frac{\partial}{\partial y^k}
\\
&& = && \tilde{U}_q - \frac{1}{2}\mathbb{H}_{u^q}^i\frac{\partial}{\partial u^i} + \frac{1}{2}u^i(A_q^jA_{i,x^j}^k - A_i^jA_{q,x^j}^k)\frac{\partial}{\partial y^k}
\\
&& = && \tilde{U}_q - \frac{1}{2}\mathbb{H}_{u^q}^i\frac{\partial}{\partial u^i} + \frac{1}{2}c_{qi}^lA_l^ku^i\frac{\partial}{\partial y^k}
\\
&& = && \tilde{U}_q - (\frac{1}{2}\mathbb{H}_{u^q}^i - \frac{1}{2}c_{qj}^iu^j)\frac{\partial}{\partial u^i}
\end{matrix}
\end{equation*}
Which delivers the desired result.
\end{proof}

And with this lemma, we get the following theorem:

\begin{theorem}
The expression $[\mathbb{G},\tilde{U}_q^H] = R_q^i\frac{\partial}{\partial u^i} \ \text{mod} \ HTG_0$ gives:
\begin{equation}
R_q^i = \frac{3}{4}c_{pq}^ru^p\mathbb{H}_{u^r}^i + \frac{1}{2}c_{qj}^i\mathbb{H}^j + \frac{1}{2}\mathbb{H}^p\mathbb{H}_{u^pu^q}^i - \frac{1}{4}\mathbb{H}_{u^q}^p\mathbb{H}_{u^p}^i + \frac{1}{4}c_{pr}^iu^r\mathbb{H}_{u^q}^p - \frac{1}{4}c_{qj}^pc_{pr}^iu^ju^r
\end{equation}
\end{theorem}

\begin{proof}
We begin by taking:
\begin{equation*}
[\mathbb{G},\tilde{U}_q^H] = [\mathbb{G}_0,\tilde{U}_q^H] + [-\mathbb{H}^i\frac{\partial}{\partial u^i},\tilde{U}_q^H]
\end{equation*}
For the first term, we have the evaluation:
\begin{equation*}
\begin{matrix}
[\mathbb{G}_0,\tilde{U}_q^H] && = && [u^p\tilde{U}_p,\tilde{U}_q^H] 
\\
&& = && [u^p\tilde{U}_p,\tilde{U}_q - \frac{1}{2}(\mathbb{H}_{u^q}^i - c_{qj}^iu^j)\frac{\partial}{\partial u^i}]
\\
&& = && [u^p\tilde{U}_p,-\frac{1}{2}(\mathbb{H}_{u^q}^i - c_{qj}^iu^j)\frac{\partial}{\partial u^i}]
\\
&& = && \frac{1}{2}(\mathbb{H}_{u^q}^p - c_{qj}^pu^j)\tilde{U}_p - \frac{1}{2}u^p(\mathbb{H}_{u^q}^i - c_{qj}u^j)[\tilde{U}_p,\frac{\partial}{\partial u^i}]
\\
&& = && \frac{1}{2}(\mathbb{H}_{u^q}^p - c_{qj}^pu^j)(\tilde{U}_p^H + \frac{1}{2}(\mathbb{H}_{u^p}^i - c_{pr}^iu^r)\frac{\partial}{\partial u^i}) - \frac{1}{2}u^p(\mathbb{H}_{u^q}^r - c_{qj}^ru^j)c_{pr}^i\frac{\partial}{\partial u^i}
\\
&& = && \frac{1}{4}(\mathbb{H}_{u^q}^p - c_{qj}^pu^j)(\mathbb{H}_{u^p}^i - c_{pr}^iu^r)\frac{\partial}{\partial u^i} - \frac{1}{2}u^p(\mathbb{H}_{u^q}^r - c_{qj}^ru^j)c_{pr}^i\frac{\partial}{\partial u^i} \ \text{mod} \ HTG_0
\\
&& = && \frac{1}{4}\mathbb{H}_{u^q}^p\mathbb{H}_{u^p}^i\frac{\partial}{\partial u^i} - \frac{1}{4}c_{qj}^pu^j\mathbb{H}_{u^p}^i\frac{\partial}{\partial u^i} + \frac{1}{4}c_{pr}^iu^r\mathbb{H}_{u^q}^p\frac{\partial}{\partial u^i} - \frac{1}{4}c_{qj}^pc_{pr}^iu^ju^r\frac{\partial}{\partial u^i}
\end{matrix}
\end{equation*}
For the second term, we have the evaluation:
\begin{equation*}
\begin{matrix}
[-\mathbb{H}^i\frac{\partial}{\partial u^i},\tilde{U}_q^H] && = && [-\mathbb{H}^i\frac{\partial}{\partial u^i},\tilde{U}_q - \frac{1}{2}\mathbb{H}_{u^q}^i\frac{\partial}{\partial u^i} + \frac{1}{2}c_{qj}^iu^j\frac{\partial}{\partial u^i}]
\\
&& = && \tilde{U}_q\mathbb{H}^i\frac{\partial}{\partial u^i} + \mathbb{H}^i[\tilde{U}_q,\frac{\partial}{\partial u^i}] + \frac{1}{2}[\mathbb{H}^i\frac{\partial}{\partial u^i},\mathbb{H}_{u^q}^i\frac{\partial}{\partial u^i}] - \frac{1}{2}c_{qj}^i[\mathbb{H}^p\frac{\partial}{\partial u^p},u^j\frac{\partial}{\partial u^i}]
\\
&& = && c_{pq}^ru^p\mathbb{H}_{u^r}^i\frac{\partial}{\partial u^i} + c_{qp}^i\mathbb{H}^p\frac{\partial}{\partial u^i} + \frac{1}{2}\mathbb{H}^p\mathbb{H}_{u^pu^q}^i\frac{\partial}{\partial u^i}
\\
&& && -\frac{1}{2}\mathbb{H}_{u^p}^p\mathbb{H}_{u^p}^i\frac{\partial}{\partial u^i} - \frac{1}{2}c_{qj}^i\mathbb{H}^j\frac{\partial}{\partial u^i} + \frac{1}{2}c_{qj}^pu^j\mathbb{H}_{u^p}^i\frac{\partial}{\partial u^i}
\\
&& = && \frac{1}{2}c_{pq}^r\mathbb{H}_{u^r}^i\frac{\partial}{\partial u^i} + \frac{1}{2}c_{qj}^i\mathbb{H}^j\frac{\partial}{\partial u^i} + \frac{1}{2}\mathbb{H}^p\mathbb{H}_{u^pu^q}^i\frac{\partial}{\partial u^i} - \frac{1}{2}\mathbb{H}_{u^q}^p\mathbb{H}_{u^p}^i\frac{\partial}{\partial u^i}
\end{matrix}
\end{equation*}
Adding these two evaluations together then gives:
\begin{equation*}
[\mathbb{G},\tilde{U}_q^H] = (\frac{3}{4}c_{pq}^ru^p\mathbb{H}_{u^r}^i + \frac{1}{2}c_{qj}^i\mathbb{H}^j + \frac{1}{2}\mathbb{H}^p\mathbb{H}_{u^pu^q}^i - \frac{1}{4}\mathbb{H}_{u^q}^p\mathbb{H}_{u^p}^i + \frac{1}{4}c_{pr}^iu^r\mathbb{H}_{u^q}^p - \frac{1}{4}c_{qj}^pc_{pr}^iu^ju^r)\frac{\partial}{\partial u^i}
\end{equation*}
And thus the desired result.
\end{proof}

Notice that the fields $\mathbb{G},\tilde{U}_q^H$ and thus $[\mathbb{G},\tilde{U}_q^H]$ are all left invariant, meaning that the $R_k^i$ coefficients we found above are also left invariant. This implies that $R_y$ is left invariant and therefore completely characterized by its expression in the Lie algebra $\mathfrak{g} = T_eG$ of $G$. We will denote $\mathfrak{g}_0 = \mathfrak{g} - 0$. The following quantity is useful for articulating this expression:

\begin{definition}
The ''spray vector field'' $\eta$ of a left invariant spray $\mathbb{G} = \mathbb{G}_0 - \mathbb{H}^i\frac{\partial}{\partial u^i}$ is defined with the map $\eta : \mathfrak{g}_0 \rightarrow \mathfrak{g} : y \mapsto \eta(y) = \mathbb{H}^i(e,y)e_i$. 
\end{definition}

Wrt $\eta$ we then define the maps:
\begin{equation*}
\begin{matrix}
D\eta(y,v) = \frac{d}{dt}\eta(y + tv)\vert_{t=0} \ \ \ , \ \ \ N(y,v) = \frac{1}{2}D\eta(y,v) - \frac{1}{2}[y,v]
\\
DN(y,v,u) = \frac{d}{dt} N(y + tu,v)\vert_{t=0}
\end{matrix}
\end{equation*}
Which we then use to express the Riemann curvature operator $R_y$ in $\mathfrak{g}$ as so:
\begin{equation}
R_y(v) = DN(y,v,\eta(y)) - N(y,N(y,v)) + N(y,[y,v]) - [y,N(y,v)]
\end{equation}
Where $y \in \mathfrak{g}_0$ and $v \in \mathfrak{g}$. This is the crucial contribution of Ming Xu in \cite{5}. It is what allows us to take our work with left invariant sprays into the Lie algebra. And it is ultimately why our algebraic approach to finding isotropic curvature even works in the first place. 

\begin{remark}
Ming Xu's paper \cite{5} is part of a trilogy of papers, the other two being \cite{6} and \cite{8}, establishing and studying the notion of a ''homogeneous spray''. The difference between a homogeneous spray and a left invariant spray is that a homogeneous spray exists on a quotient $G/H$ of a Lie group whereas a left invariant spray just exists on a Lie group $G$. There are more nuances to consider with a homogeneous spray as a result of this quotient being the base manifold. See Ming Xu's papers for details. Ming Xu's principal motivation was to generalize the curvature equations of Libing Huang from homogeneous Finsler geometry to spray geometry, and this was accomplished with his model for homogeneous spray geometry. See \cite{9}, \cite{10} and \cite{11} for Huang's work as well as \cite{12} for a good textbook on the subject of homogeneous Finsler geometry.
\end{remark}

\section{Isotropic Curvature for Left Invariant Sprays}
\subsection{Left Invariance for Isotropy} 
We now begin with the contributions of this paper. In the previous section, we found that the Riemann curvature operator $R_{(g,y)} : T_gG \rightarrow T_gG$ for a left invariant spray $\mathbb{G}$ on a Lie group $G$ was itself left invariant. Put another way, we found that:
\begin{equation}
R_{(g,d_eL_gy)} \circ d_eL_g = d_eL_g \circ R_{(e,y)}
\end{equation}
For all $y \in \mathfrak{g}_0$ and $g \in G$. (Note that for some map $\varphi : M \rightarrow N$ we denote $d_x\varphi := d\varphi_x$.) For such a curvature operator, we want to know that isotropy is necessarily and sufficiently deduced by the evaluation of $R_{(e,y)}$ alone. This is confirmed by the following proposition:

\begin{proposition}
$R_{(e,y)}$ is isotropic iff $R_{(g,y)}$ is isotropic for all $g \in G$.
\end{proposition}

\begin{proof}
The essence of the proof is demonstrating that isotropy for $R_{(e,y)}$ translates to isotropy for $R_{(g,d_eL_gy)}$. Begin by recalling that, in general: $R_{(g,y)}(v) = R_k^i(g,y)v^ke_i$ where $R(g,y) = \frac{1}{n-1}R_m^m(g,y)$. We say that $R_{(g,y)}$ is isotropic iff $R_k^i(g,y) = R(g,y)\delta_k^i - \frac{1}{2}y^iR_{y^k}$. Interpret this through matrix algebra, reading $R_{(g,y)}$ as the matrix posed by
$\begin{bmatrix}
R_k^i(g,y)
\end{bmatrix}_{i,k}$. Now $R(g,y) = \frac{1}{n-1}\tr R_{(g,y)}$ and $R_{(g,y)}$ is isotropic iff $R_{(g,y)} = R(g,y) \cdot \id_n - \frac{1}{2}\vec{y}
\begin{bmatrix}
R_{y^k}(g,y)
\end{bmatrix}_{1,k}$. With this perspective in mind, return now to the left invariant Riemann curvature operator. Observe that:
\begin{equation*}
\begin{matrix}
R(e,y) && = && \frac{1}{n-1}\tr R_{(e,y)}
\\
&& = && \frac{1}{n-1} \tr( (d_eL_g)^{-1} \circ R_{(g,d_eL_gy)} \circ d_eL_g)
\\
&& = && \frac{1}{n-1}\tr R_{(g,d_eL_gy)}
&& = && R(g,d_eL_gy)
\end{matrix}
\end{equation*}
Now suppose that $R_{(e,y)}$ is isotropic, that is:
\begin{equation*}
R_{(e,y)} = R(e,y) \cdot \id_n - \frac{1}{2}\vec{y}
\begin{bmatrix}
R_{y^k}(e,y)
\end{bmatrix}_{1,k}
\end{equation*}
One can then say that:
\begin{equation*}
R_{(g,d_eL_gy)} = d_eL_g \circ R_{(e,y)} \circ (d_eL_g)^{-1} = R(g,d_eL_gy) \cdot \id_n - \frac{1}{2} (d_eL_g\vec{y}) \cdot 
\begin{bmatrix}
R_{y^k}(e,y)
\end{bmatrix}_{1,k}
\circ (d_eL_g)^{-1}
\end{equation*}
Per each $g \in G$ one has $\tilde{L}_g : TG_0 \rightarrow TG_0 : (h,y) \mapsto (gh,d_hL_gy)$. Clearly $R(e,y) = R(g,d_eL_gy) = R \circ \tilde{L}_g(e,y)$ and so as a result: $d_{(e,y)}R = d_{(g,d_eL_gy)}R \circ d_{(e,y)}\tilde{L}_g$. The differentials involved take the following forms:
\begin{equation*}
d_{(x,y)}R = 
\begin{bmatrix}
R_{x^k}(x,y) & \vert & R_{y^k}(x,y)
\end{bmatrix}
\ \ \ , \ \ \ 
d_{(e,y)}\tilde{L}_g = 
\begin{bmatrix}
d_eL_g & 0 \\ ... & d_eL_g
\end{bmatrix}
\end{equation*}
From $d_{(e,y)}R = d_{(g,d_eL_gy)}R \circ d_{(e,y)}\tilde{L}_g$ and the above, it then follows that:
\begin{equation*}
\begin{bmatrix}
R_{y^k}(e,y)
\end{bmatrix}_{1,k}
= 
\begin{bmatrix}
R_{y^k}(g,d_eL_gy)
\end{bmatrix}_{1,k} \circ d_eL_g
\end{equation*}
Meaning that:
\begin{equation*}
R_{(g,d_eL_gy)} = R(g,d_eL_gy) \cdot \id_n - \frac{1}{2}(d_eL_g\vec{y})
\begin{bmatrix}
R_{y^k}(g,d_eL_gy)
\end{bmatrix}_{1,k}
\end{equation*}
Delivering the desired result.
\end{proof}

By this result: To show that $R_y$ wrt $\mathbb{G}$ is isotropic, we need only demonstrate that $R_{(e,y)}$ is isotropic. And so our study of isotropic curvature for left invariant sprays can be wholly isolated to the context of the Lie algebra $\mathfrak{g} = T_eG$ on $G$ wlog. 

\subsection{The Three Cases of Isotropy} 
We have thus far demonstrated that for a left invariant spray $\mathbb{G}$ on a Lie group $G$, both the Riemann curvature operator and the quality of having isotropic curvature are wholly determined in the Lie algebra $\mathfrak{g}$. So moving forward, we will be working entirely in the Lie algebra. We will start with a given Lie algebra $\mathfrak{g}$ and assume that $G$ is some Lie group associated to it by way of $\mathfrak{g} = T_eG$. Such a $G$ is guaranteed by Lie's third theorem. Now, recall from Theorem 26 the formula we had for $R_k^i$, written more plainly as so:
\begin{equation*}
R_k^i = \frac{1}{2}\mathbb{H}_{y^jy^k}^i\mathbb{H}^j + (-\frac{1}{4})\mathbb{H}_{y^j}^i\mathbb{H}_{y^k}^j + (\frac{3}{4}c_{lk}^jy^l)\mathbb{H}_{y^j}^i + (\frac{1}{4}c_{jl}^iy^l)\mathbb{H}_{y^k}^j + (-\frac{1}{2}c_{jk}^i)\mathbb{H}^j + (-\frac{1}{4}c_{jl}^ic_{mk}^l)y^jy^m
\end{equation*}
There are some obvious ansatzes one can apply to make this expression less daunting. One can assume that $\mathbb{H}^i \equiv 0$, in which case the left invariant spray $\mathbb{G}$ becomes $\mathbb{G}_0$ and $R_k^i = -\frac{1}{4}c_{jl}^ic_{mk}^ly^jy^m$. The study of isotropic curvature here shall be referred to as the ''bi-invariant isotropy'' case. Alternatively, one could assume that $c_{jk}^i \equiv 0$, in which case $\mathfrak{g}$ is an abelian Lie algebra and $R_k^i = \frac{1}{2}\mathbb{H}_{y^jy^k}\mathbb{H}^j - \frac{1}{4}\mathbb{H}_{y^j}^i\mathbb{H}_{y^k}^j$. The study of isotropic curvature here shall be referred to as the ''abelian isotropy'' case. Finally, one could assume that both $\mathbb{H}^i \not \equiv 0$ and $c_{jk}^i \not \equiv 0$, in which case one must grapple with the full expression above. The study of isotropic curvature here shall be referred to as the ''left invariant isotropy'' case. 

\begin{remark}
One can picture these three cases as forming the spectrum:
$$\
\text{bi-invariant isotropy} \longleftarrow  \text{left invariant isotropy} \longrightarrow \text{abelian isotropy}
$$
Where the cases of bi-invariant isotropy and abelian isotropy function as extremes for the general quality of left invariant isotropy on Lie groups.
\end{remark}

\subsection{The Case of Bi-Invariant Isotropy}
Take some Lie algebra $\mathfrak{g}$. We know it is associated to some Lie group $G$ which itself has a bi-invariant spray $\mathbb{G}_0$. The Riemann curvature operator for $\mathbb{G}_0$ is given by $R_y(v) = -\frac{1}{4}[y,[y,v]]$ within $\mathfrak{g}$. We say that $\mathfrak{g}$ has ''bi-invariant isotropy'' or is ''bi-invariant isotropic'' if this curvature operator $R_y(v)$ is isotropic. We want to deduce a necessary and sufficient criterion on $\mathfrak{g}$ for such isotropy to occur. To begin, denote $\ad_y(v) = [y,v]$ and see that $R_y(v) = -\frac{1}{4}\ad_y^2(v)$. It is easy to see that $R_y$ is isotropic iff $\ad_y^2$ is isotropic. So for brevity, our focus will be on $\ad_y^2$. Recall the following definition from Lie theory:

\begin{definition}
The ''Killing form'' of a Lie algebra $\mathfrak{g}$ is the symmetric, bilinear form $B : \mathfrak{g} \times \mathfrak{g} \rightarrow \mathbb{R}$ defined by $B(x,y) = \tr(\ad_x\ad_y)$. 
\end{definition}

See that $\tr(\ad_y^2) = B(y,y)$. So if $\ad_y^2$ is isotropic, then one must have $\ad_y^2 = \frac{1}{n-1}B(y,y)v - \frac{1}{n-1}\frac{1}{2}(B_{y^k}(y,y)v^k)y$. Since $B(\cdot,\cdot)$ is symmetric and bilinear, it follows that $\frac{1}{2}B_{y^k}(y,y)v^k = \frac{1}{2} \cdot 2B(y,e_k)v^k = B(y,v)$. This then means that:
\begin{equation}
\ad_y^2(v) = -\frac{1}{n-1}B(y,v)y + \frac{1}{n-1}B(y,y)v
\end{equation}
Necessarily when $\ad_y^2$ and thus $R_y$ is isotropic.

Denote $a(y,v) = -\frac{1}{n-1}B(y,v)$. This then turns the above expression into:
\begin{equation}
\ad_y^2(v) = a(y,v)y - a(y,y)v
\end{equation}
Compare this with Remark 14 to see a striking similarity. It is obvious from the above that if $\ad_y^2$ is isotropic then $\ad_y^2(v) \in \spann(y,v)$ necessarily. But does the converse hold? Indeed it does, as shown by the following result:

\begin{lemma}
$\ad_y^2(v)$ is isotropic iff $\ad_y^2(v) \in \spann(y,v)$ for all $y,v \in \mathfrak{g}$ where $y \neq 0$.
\end{lemma}

\begin{proof}
The rightward implication is already established, so the leftward implication will be our sole concern. To begin, suppose that $\ad_y^2(v) \in \spann(y,v)$. Since $y \neq 0$ and $\langle y \rangle \subseteq \ker(\ad_y^2)$, one may take the quotient $q : \mathfrak{g} \rightarrow \mathfrak{g}/\langle y \rangle$ and define the map $\overline{\ad_y^2} : \mathfrak{g}/\langle y \rangle \rightarrow \mathfrak{g}/\langle y \rangle$ st $\overline{\ad_y^2} \circ q = q \circ \ad_y^2$. See that $\overline{\ad_y^2}([v]) = [\ad_y^2(v)] \in \langle [v] \rangle$. This implies that $\overline{\ad_y^2}$ is a linear map preserving the lines of its linear space. Such a map must be of the form $\overline{\ad_y^2} = k(y)\id$ where $k(y)$ is some scalar wrt $y$. As a result, one has $\overline{\ad_y^2}([v]) = [k(y)v] = [\ad_y^2(v)]$ which implies that $[\ad_y^2(v) - k(y)v] = [0] \in \mathfrak{g}/\langle y \rangle$ and thus that $\ad_y^2(v) - k(y)v \in \langle y \rangle$. This means that for each $y,v$ one has some scalar $a(y,v)$ st $\ad_y^2(v) - k(y)v = a(y,v)y$ and thus that $\ad_y^2(v) = a(y,v)y + k(y)v$.

A few observations are immediate. First, because $\ad_y^2(y) = 0$, one must have $k(y) = -a(y,y)$ and so may write $\ad_y^2(v) = a(y,v)y - a(y,y)v$. Second, since $\ad_y^2(v)$ is linear wrt $v$, it must be that $a(y,v)$ is linear wrt $v$ as well. For $v,w \in \mathfrak{g}$ we have $\ad_y^2(v+w) - \ad_y^2(v) - \ad_y^2(w) = 0$ which gives $(a(y,v+w)-a(y,v)-a(y,w))y = 0$. Knowing $y \neq 0$ then confirms the desired result. By taking the trace of both sides, it then follows that $B(y,y) = \tr(\ad_y^2) = -(n-1) \cdot a(y,y)$ and thus that $a(y,y) = -\frac{1}{n-1}B(y,y)$. Noticing these things then suggests our strategy. If we show that $a(y,v)$ is a symmetric, bilinear form on $\mathfrak{g} \times \mathfrak{g}$, then we would have $a(y,v) = -\frac{1}{n-1}B(y,v)$ by polarization, giving $\ad_y^2$ the form it requires to be isotropic.

To accomplish this, we must first show that $a(y,v)$ is continuous on $\mathfrak{g}_0 \times \mathfrak{g}$. Since $a(y,y) = -\frac{1}{n-1}B(y,y)$, it then follows that $a(y,v)y = \ad_y^2(v) + a(y,y)v$, making it continuous. With a choice of basis $\lbrace e_i \rbrace$, one writes $a(y,v)y$ as $a(y,v)y^ie_i = (c_{jl}^ic_{mk}^ly^jy^mv^k + a(y,y)v^i)e_i$. Note that $y = y^ie_i \in \mathfrak{g}_0 = \bigcup_{i = 1}^n \lbrace y^i \neq 0 \rbrace$. Therefore: $\mathfrak{g}_0 \times \mathfrak{g} = \bigcup_{i = 1}^n \lbrace y^i \neq 0 \rbrace \times \mathfrak{g}$. Consider $a(y,v)y$ on some $\lbrace y^i \neq 0 \rbrace \times \mathfrak{g}$. On it, one may write $a(y,v) = (y^i)^{-1}(c_{jl}^ic_{mk}^ly^jy^mv^k - \frac{1}{n-1}B(y,y)v^i)$, which is clearly continuous. Doing this for all $\lbrace y^i \neq 0 \rbrace \times \mathfrak{g}$ demonstrates the continuity of $a(y,v)$ on $\mathfrak{g}_0 \times \mathfrak{g}$ as desired.

Now we want to show that $a(y,v)$ is symmetric, that is $a(y,v) = a(v,y)$ for $(y,v) \in \mathfrak{g}_0 \times \mathfrak{g}_0$. To do this, first suppose that $y,v$ are linearly independent. Then consider the case of $[y,v] = 0$. One has $a(y,v)y - a(y,y)v = \ad_y^2(v) = 0 = \ad_v^2(y) = a(v,y)v - a(v,v)y$ and so $a(y,v) = 0 = a(v,y)$. Now consider the case of $[y,v] \neq 0$. Terminate the $v$ part in $\ad_y^2(v)$ by taking $\ad_v(\ad_y^2(v)) = a(y,v)\ad_v(y) = -a(y,v)\ad_y(v)$ and the $y$ part in $\ad_v^2(y)$ by taking $\ad_y(\ad_v^2(y)) = a(v,y)\ad_y(v)$. This together then yields $(a(v,y) - a(y,v))\ad_y(v) = \ad_y(\ad_v^2(y)) + \ad_v(\ad_y^2(v)) = \ad_v\ad_y(\ad_y(v)) - \ad_y\ad_v(\ad_y(v)) = -(\ad_y\ad_v - \ad_v\ad_y)(\ad_y(v)) = -\ad_{\ad_y(v)}(\ad_y(v)) = 0$, granting $a(y,v) = a(v,y)$. This proves that $a(y,v)$ is symmetric on the linearly independent pairs $(y,v) \in \mathfrak{g}_0 \times \mathfrak{g}$. That such pairs form a dense set and $a(y,v)$ is continuous on $\mathfrak{g}_0 \times \mathfrak{g}$ then confirms that $a(y,v) = a(v,y)$ everywhere on $\mathfrak{g}_0 \times \mathfrak{g}_0$.

To summarize: We have $a(y,v)$ continuous and linear wrt $v$ on $\mathfrak{g}_0 \times \mathfrak{g}$, and symmetric on $\mathfrak{g}_0 \times \mathfrak{g}_0$. To take it to $\mathfrak{g} \times \mathfrak{g}$, we assign $a(0,v) := 0$. Is this a continuous extension? Take some $(y_n,v_n) \rightarrow (0,v_\infty)$. Wlog, suppose that $y_n,v_n \neq 0$ always. Per each $n$, the vectors $y_n,v_n \in \mathfrak{g}$ constitute the directions $\hat{y}_n,\hat{v}_n \in S^{n-1} \subseteq \mathfrak{g}$. In terms of these directions, one may write: $a(y_n,v_n) = a(\vert\vert y_n\vert\vert \cdot \hat{y}_n, \vert\vert v_n\vert\vert \cdot \hat{v}_n) = \vert\vert v_n\vert\vert \cdot a(\vert\vert y_n\vert\vert \cdot \hat{y}_n,\hat{v}_n) = \vert\vert v_n\vert\vert \cdot a(\hat{v}_n,\vert\vert y_n\vert\vert \cdot \hat{y}_n) = \vert\vert v_n\vert\vert \cdot \vert\vert y_n\vert\vert \cdot a(\hat{v}_n,\hat{y}_n) = \vert\vert v_n\vert\vert \cdot \vert\vert y_n\vert\vert \cdot a(\hat{y}_n,\hat{v}_n)$. The set $S^{n-1} \times S^{n-1} \subseteq \mathfrak{g}_0 \times \mathfrak{g}_0$ giving the direction pairs is compact and so $\vert a(y,v)\vert$ has a maximum $M$ on it. One can use this to then write: $\vert a(y_n,v_n)\vert = \vert\vert v_n\vert\vert \cdot \vert\vert y_n\vert\vert \cdot \vert a(\hat{y}_n,\hat{v}_n)\vert \leq \vert\vert v_n\vert\vert \cdot \vert\vert y_n\vert\vert \cdot M \rightarrow 0^+$ as $y_n \rightarrow 0$. This then means that $a(y_n,v_n) \rightarrow 0 = a(0,v_\infty)$, thereby making the extension continuous. Extending $a(y,v)$ in this manner allows us to say that it is a symmetric, bilinear form on $\mathfrak{g}$. Since $a(y,y) = -\frac{1}{n-1}B(y,y)$, polarization gives us $a(y,v) = -\frac{1}{n-1}B(y,v)$, thereby making $\ad_y^2$ isotropic as desired.
\end{proof}

\begin{remark}
The proof of the above lemma was done over $\mathbb{R}$ but is equally applicable over $\mathbb{C}$. Although our interest is largely on real Lie algebras, we will dip slightly into complex Lie algebras in the latter part of this section.
\end{remark}

\begin{remark}
In general: If you have $B_y(v) : \mathbb{R}^n \rightarrow \mathbb{R}^n$ for $y \neq 0$ characterized by $B_y(v) = b(y,v)y - b(y,y)v$ where $b(y,v)$ is a symmetric bilinear form, then $B_y(v)$ must be an isotropic operator.
\end{remark}

We have in essence proven the following result:

\begin{theorem}
$\mathfrak{g}$ has bi-invariant isotropy iff $\ad_y^2(v) \in \spann(y,v)$ for all $y,v \in \mathfrak{g}$. 
\end{theorem}

This gives a complete characterization of those Lie algebras with bi-invariant isotropy and thus those Lie groups whose bi-invariant spray has isotropic curvature. 

Now, what are some examples of such algebras? One way we can find examples is by direct computation on low dimensional Lie algebras. Recall that a Lie algebra $\mathfrak{g}$ on $\mathbb{R}^n$ when equipped with a basis $\lbrace e_i \rbrace$ has structure constants $\lbrace c_{jk}^i \rbrace$ that are unique up to isomorphism and change of basis. We check that $\mathfrak{g}$ is bi-invariant isotropic by verifying the structure constants in the following manner: Denote $p_{ikjm} = -\frac{1}{4}c_{jl}^ic_{mk}^l$ st $R_k^i = p_{ikjm}y^jy^m$. Denote $\rho_{jm} = \frac{1}{n-1}p_{kkjm}$ st $R = \frac{1}{n-1}R_k^k = \rho_{jm}y^jy^m$. We desire $R_k^i = R\delta_k^i - \frac{1}{2}R_{y^k}y^i$. Denote $r_{ikjm} = \rho_{jm}\delta_k^i - \frac{1}{2}\rho_{km}\delta_j^i - \frac{1}{2}\rho_{jk}\delta_m^i$. See that $R_k^i = R\delta_k^i - \frac{1}{2}R_{y^k}y^i$ iff $p_{ikjm}y^jy^m = r_{ikjm}y^jy^m$ iff $p_{ikjm} + p_{ikmj} = r_{ikjm} + r_{ikmj}$. So, if $\lbrace c_{jk}^i \rbrace$ are st $p_{ikjm} + p_{ikmj} = r_{ikjm} + r_{ikmj}$ then $\mathfrak{g}$ has bi-invariant isotropy. Further recall that the low dimensional Lie algebras $\mathfrak{g}$ are completely classified for $1 \leq \dim\mathfrak{g} \leq 4$ and that there are only finitely many families of Lie algebras in each such dimension. So, we have only finitely many families of $\lbrace c_{jk}^i \rbrace$ to check per each dimension. Using Mathematica to crank this out yields the following data for whom the positives give us our desired examples:

\begin{example}
We use the Mubarakzyanov classification for the low dimensional Lie algebras and Mathematica for the computations. We avoid $\dim\mathfrak{g} = 1$. Trivially any $\dim\mathfrak{g} = 2$ algebra has bi-invariant isotropy. For this reason, in this section, we assume that $\dim\mathfrak{g} \geq 3$ always. For $\dim\mathfrak{g} = 3,4$ we have the following data:
\newpage
\begin{table}[htbp]
  \caption[Computed verification of bi-invariant isotropy for the classes of three dimensional Lie algebras following the Mubarakzyanov classification.]{Data for $\dim\mathfrak{g} = 3$ case:}
  \label{tab:my_label}
  \centering
  \begin{tabular}{llr}
    \hline
    \textbf{Lie Algebra} & \textbf{Structure Constants} & \textbf{Bi-Invariant Isotropic?} \\
    \hline
$3\mathfrak{g}_1$ & $c_{jk}^i \equiv 0$ & YES 
\\
$\mathfrak{g}_{2,1} \oplus \mathfrak{g}_1$ & $c_{13}^3 \equiv 1$ & NO 
\\
$\mathfrak{g}_{3,1}$ & $c_{23}^1 \equiv 1$ & YES 
\\
$\mathfrak{g}_{3,2}$ & $c_{13}^1 = c_{23}^1 = c_{23}^2 = 1$ & NO
\\
$\mathfrak{g}_{3,3}$ & $c_{13}^1 = c_{23}^2 = 1$ & YES
\\
$\mathfrak{g}_{3,4}^\alpha$ & $c_{13}^1 = 1 \ , \ c_{23}^2 = \alpha$  with $\alpha \in [-1,0) \cup (0,1)$ & YES if $\alpha = -1$
\\
$\mathfrak{g}_{3,5}^\beta$ & $c_{13}^1 = c_{23}^2 = \beta \ , \ c_{31}^2 = c_{23}^1 = 1$ with $\beta \geq 0$ & YES if $\beta = 0$
\\
$\mathfrak{g}_{3,6}$ & $c_{12}^1 = c_{23}^3 = 1 \ , \ c_{13}^2 = 2$ & YES
\\
$\mathfrak{g}_{3,7}$ & $c_{23}^1 = c_{31}^2 = c_{12}^3 = 1$ & YES
\\
    \hline
  \end{tabular}
\end{table}

\newpage
\begin{table}[htbp]
  \caption[Computed verification of bi-invariant isotropy for the classes of four dimensional Lie algebras following the Mubarakzyanov classification.]{Data for $\dim\mathfrak{g} = 4$ case:}
  \label{tab:my_label}
  \centering
  \begin{tabular}{llr}
    \hline
    \textbf{Lie Algebra} & \textbf{Structure Constants} & \textbf{Bi-Invariant Isotropic?} \\
    \hline
    $4\mathfrak{g}_1$ & $c_{jk}^i \equiv 0$ & YES
\\
$\mathfrak{g}_{2,1} \oplus 2\mathfrak{g}_1$ & $c_{12}^1 = 1$ & NO
\\
$2\mathfrak{g}_{2,1}$ & $c_{12}^1 = c_{34}^3 = 1$ & NO
\\
$\mathfrak{g}_{3,1} \oplus \mathfrak{g}_1$ & $c_{23}^1 = 1$ & YES
\\
$\mathfrak{g}_{3,2} \oplus \mathfrak{g}_1$ & $c_{13}^1 = c_{23}^1 = c_{23}^2 = 1$ & NO
\\
$\mathfrak{g}_{3,3} \oplus \mathfrak{g}_1$ & $c_{13}^1 = c_{23}^2 = 1$ & NO
\\
$\mathfrak{g}_{3,4}^\alpha \oplus \mathfrak{g}_1$ & $c_{13}^1 = 1 \ , \ c_{23}^2 = \alpha$ with $\alpha \in [-1,0) \cup (0,1)$ & NO
\\
$\mathfrak{g}_{3,5}^\beta \oplus \mathfrak{g}_1$ & $c_{13}^1 = c_{23}^2 = \beta \ , \ c_{31}^2 = c_{23}^1 = 1$ with $\beta \geq 0$ & NO
\\
$\mathfrak{g}_{3,6} \oplus \mathfrak{g}_1$ & $c_{12}^1 = c_{23}^3 = 1 \ , \ c_{13}^2 = 2$ & NO
\\
$\mathfrak{g}_{3,7} \oplus \mathfrak{g}_1$ & $c_{12}^3 = c_{23}^1 = c_{31}^2 = 1$ & NO
\\
$\mathfrak{g}_{4,1}$ & $c_{24}^1 = c_{34}^2 = 1$ & NO
\\
$\mathfrak{g}_{4,2}^\beta$ & $c_{14}^1 = \beta \ , \ c_{24}^2 = c_{34}^2 = c_{34}^3 = 1$ with $\beta \neq 0$ & NO
\\
$\mathfrak{g}_{4,3}$ & $c_{14}^1 = c_{34}^2 = 1$ & NO
\\
$\mathfrak{g}_{4,4}$ & $c_{14}^1 = c_{24}^1 = c_{24}^2 = c_{34}^2 = c_{34}^3 = 1$ & NO
\\
$\mathfrak{g}_{4,5}^{(\beta,\gamma)}$ & $c_{14}^1 = 1 \ , \ c_{24}^2 = \beta \, \ c_{34}^3 = \gamma$ & YES if $\vert\beta\vert = \vert\gamma\vert = 1$
\\
& with $-1 < \gamma \leq \beta \leq 1 \ , \ \beta\gamma \neq 0$ 
&
\\
&
or $\gamma = -1 \ , \ 0 < \beta \leq 1$
& 
\\
$\mathfrak{g}_{4,6}^{(\alpha,\beta)}$ & $c_{14}^1 = \alpha \ , \ c_{24}^2 = c_{34}^3 = \beta$ & NO
\\
&
$c_{42}^3 = c_{34}^2 = 1$ with $\alpha > 0$
&
\\
$\mathfrak{g}_{4,7}$ & $c_{23}^1 = c_{24}^2 = c_{34}^2 = c_{34}^3 = 1 \ , \ c_{14}^1 = 2$ & NO
\\
$\mathfrak{g}_{4,8}^\beta$ & $c_{23}^1 = c_{24}^2 = 1 \ , \ c_{14}^1 = 1 + \beta$ & NO
\\
&
$c_{34}^3 = \beta$ with $-1 \leq \beta \leq 1$
&
\\
$\mathfrak{g}_{4,9}^\alpha$ & $c_{23}^1 = c_{42}^3 = c_{34}^2 = 1 \ , \ c_{14}^1 = 2\alpha$ & NO \\ & $c_{24}^2 = c_{34}^3 = \alpha$ with $\alpha \geq 0$ &
\\
$\mathfrak{g}_{4,10}$ & $c_{13}^1 = c_{23}^2 = c_{41}^2 = c_{24}^1 = 1$ & NO
\\
    \hline
  \end{tabular}
\end{table}
\end{example}

\newpage
\begin{remark}
The above data speaks to the rarity of bi-invariant isotropy across Lie algebras. Quite a few dimension 3 Lie algebras have bi-invariant isotropy but almost none of the dimension 4 Lie algebras do. This isn't surprising, since, broadly speaking, isotropic curvature is not at all a common occurrence for sprays. Furthermore, in those parametrized families of Lie algebras, the Lie algebras with bi-invariant isotropy only occur for a very specific subset of those parameters.  
\end{remark}

To find examples in higher dimensions, we must rely more on structural criteria. One way we can accomplish this is by taking the criterion $\ad_y^2(v) \in \spann(y,v)$ on $\mathfrak{g}$ established by Theorem 35 and sharpening it into something more exclusive but easier to find examples for. Two such criteria will be considered. The first being that we require $\ad_y(v) \in \spann(y,v)$ for all $y,v \in \mathfrak{g}$. The second being that we require $\ad_y\ad_z(v) \in \spann(z,v)$ for all $y,z,v \in \mathfrak{g}$.

Those algebras $\mathfrak{g}$ with $\ad_y(v) \in \spann(y,v)$ are characterized by the following proposition:

\begin{proposition}
$\mathfrak{g}$ is a Lie algebra for which $[y,v] = \ad_y(v) \in \spann(y,v)$ for all $y,v \in \mathfrak{g}$ iff there is a linear functional $l \in \mathfrak{g}^*$ st $[y,v] = l(y)v - l(v)y$ for all $y,v \in \mathfrak{g}$.
\end{proposition}

\begin{proof}
The leftward implication is trivial, so our focus will be on the rightward implication. Take some $\mathfrak{g}$ for which $[y,v] \in \spann(y,v)$ for all $y,v \in \mathfrak{g}$. Give it a basis $\lbrace e_i \rbrace$. One then has $[e_j,e_k] = c_{jk}^ie_i \in \spann(e_j,e_k)$, which implies that $c_{jk}^i = 0$ for $i \neq j,k$ and thus that $[e_j,e_k] = c_{jk}^je_j + c_{jk}^ke_k$. Take some $e_l$ and evaluate $[e_j,e_k-e_l] = [e_j,e_k] - [e_j,e_l] = c_{jk}^ke_k - c_{jl}^le_l + (c_{jk}^k - c_{jl}^j)e_j$. To satisfy $[e_j,e_k-e_l] \in \spann(e_j,e_k-e_l)$, one must have $c_{jk}^k = c_{jl}^l$ and so the structure constant $c_{jk}^k$ depends only on $j$. With all this in mind, now consider that $[y,v] = c_{jk}^iy^jv^ke_i = c_{jk}^jy^jv^ke_j + c_{jk}^ky^jv^ke_k = (c_{jk}^ky^j)v^ke_k - (c_{kj}^jv^k)y^je_j$. Define $l_j = c_{jk}^k$ and take $l(y) = l_jy^j$. The invariance of $c_{jk}^k$ wrt $k$ makes $l_j$ well defined and so $l \in \mathfrak{g}^*$ is the desired linear functional.
\end{proof}

\begin{remark}
Those algebras characterized by Proposition 38 relate to Riemannian geometry in the following way: Take some Lie group $G$ whose Lie algebra $\mathfrak{g}$ is characterized by Proposition 38 wrt some linear functional $l \in \mathfrak{g}^*$. Equip $G$ with a Riemannian metric $g$ that is left invariant. In ''Special Example 1.7'' of his paper \cite{13}, Milnor shows that $g$ must have constant sectional curvature given by $K = -||l||^2$. If the sectional curvature is a constant $K$, then $R_y(v) = Kg(y,y)v - Kg(y,v)y$. Clearly $R_y$ is isotropic wrt $R = Kg(y,y)$ and so the spray induced by $g$ must be isotropic. It then follows that the $\mathfrak{g}$ of Proposition 38 give not only a bi-invariant spray with isotropic curvature, but also a left invariant Riemannian geodesic spray with isotropic curvature. Milnor, in his paper, makes a general study of left invariant Riemannian metrics on Lie groups, so see his paper for more details.
\end{remark}

From the proposition, it is obvious that these algebras give this collection of examples:
\begin{example}
Take $\mathbb{R}^n$. Take some linear functional $l$ on $\mathbb{R}^n$. Define a Lie bracket $[y,v] = l(y)v - l(v)y$ to induce a Lie algebra $\mathfrak{g}$ on $\mathbb{R}^n$. Then $\mathfrak{g}$ has bi-invariant isotropy. 
\end{example}

These are very elementary examples. Proposition 38 tells us that if we want something more sophisticated then we must have $\ad_y(v) \notin \spann(y,v)$ for some $y,v \in \mathfrak{g}$. 

Those algebras $\mathfrak{g}$ with $\ad_y\ad_z(v) \in \spann(z,v)$ are characterized by the following theorem:

\begin{proposition}
$\mathfrak{g}$ is a Lie algebra for which $[y,[z,v]] \in \spann(z,v)$ for all $y,z,v \in \mathfrak{g}$ iff there is a symmetric, bilinear form $a(\cdot,\cdot)$ st $[y,[z,v]] = a(y,v)z - a(y,z)v$ for all $y,z,v \in \mathfrak{g}$.
\end{proposition}

\begin{proof}
The leftward implication is trivial, so our focus will be on the rightward implication. Take some $\mathfrak{g}$ for which $[y,[z,v]] \in \spann(z,v)$ for all $y,z,v \in \mathfrak{g}$. Give it a basis $\lbrace e_i \rbrace$. One then has $[e_j,[e_k,e_m]] = c_{jl}^ic_{km}^le_i \in \spann(e_k,e_m)$. This only happens if $c_{jl}^ic_{km}^l = 0$ for $i \neq k,m$ meaning $[e_j,[e_k,e_m]] = c_{jl}^kc_{km}^le_k + c_{jl}^mc_{km}^le_m$. Next, take some $e_b$, and see that: $[e_j,[e_k-e_b,e_m]] = [e_j,[e_k,e_m]] - [e_j,[e_b,e_m]] = c_{jl}^kc_{km}^le_k - c_{jl}^bc_{bm}^le_b + (c_{jl}^mc_{km}^l - c_{jl}^mc_{bm}^l)e_m$. One has $[e_j,[e_k-e_b,e_m]] \in \spann(e_k-e_b,e_m)$ iff $c_{jl}^kc_{km}^l = c_{jl}^bc_{bm}^l$, so we now know that $c_{jl}^kc_{km}^l$ is invariant wrt $k$. Now, since $(y,z,v) \mapsto [y,[z,v]]$ is a trilinear function, we can write: $[y,[z,v]] = y^jz^kv^m[e_j,[e_k,e_m]] = c_{jl}^kc_{km}^ly^jv^m \cdot z^ke_k - c_{jl}^mc_{mk}^ly^jz^k \cdot v^me_m = (c_{jl}^kc_{km}^ly^jv^m) \cdot \vec{z} - (c_{jl}^mc_{mk}^ly^jz^k) \cdot \vec{v}$. Defining $a(y,v) = c_{jl}^kc_{km}^ly^jv^m$ then grants $[y,[z,v]] = a(y,v)z - a(y,z)v$. Clearly $a(y,v)$ is bilinear. It is also symmetric, since by the Jacobi identity: $[y,[z,v]] + [v,[y,z]] + [z,[v,y]] = a(y,v)z - a(y,z)v + a(v,z)y - a(v,y)z + a(z,y)v - a(z,v)y = (a(y,v) - a(v,y))z + (a(z,y) - a(y,z))v + (a(v,z) - a(z,v))y = 0$. As $\dim\mathfrak{g} \geq 3$ by assumption, we can choose $v \notin \spann(y,z)$ which necessitates $a(z,y) = a(y,z)$ as a result. This gives the symmetry, and concludes the proof.
\end{proof}

\begin{remark}
One can prove, independently of Theorem 35 or Lemma 32, that if $\mathfrak{g}$ satisfies $\dim\mathfrak{g} \geq 3$ and $\ad_y\ad_z(v) = a(y,v)z - a(y,z)v$ for all $y,z,v \in \mathfrak{g}$ wrt some $a : \mathfrak{g}^2 \rightarrow \mathbb{R}$, then $\mathfrak{g}$ must have bi-invariant isotropy. 
\end{remark}

For examples more sophisticated than those posed by Proposition 38, we must refer to the proof of Proposition 41. There we demonstrated that if one has $\sum_l c_{jl}^ic_{km}^l = 0$ for $i \neq k,m$ and $\sum_l c_{jl}^kc_{km}^l$ invariant wrt $k$ for the structure constants $\lbrace c_{jk}^i \rbrace$ of $\mathfrak{g}$, then $\mathfrak{g}$ has bi-invariant isotropy. We can then look for examples by designing $c_{jk}^i$ to meet these specifications. Here are a few such algebras:

\begin{example}
Denote $\mathfrak{h}_5$ to be the five dimensional Heisenberg Lie algebra on $\mathbb{R}^5$ for which one has the structure constants: $c_{12}^5 = c_{34}^5 = 1$ wrt the basis $\lbrace e_i \rbrace$. Observe that $c_{jl}^ic_{km}^l \equiv 0$. This algebra thus trivially satisfies the requirements.
\end{example}

\begin{example}
Denote $\mathfrak{f}$ to be the five dimensional Lie algebra on $\mathbb{R}^5$ for which one has the structure constants: $c_{12}^2 = c_{31}^3 = c_{14}^4 = c_{51}^5 = 1$ wrt the basis $\lbrace e_i \rbrace$. See that the only cases of $c_{jl}^ic_{km}^l \neq 0$ to be found up to antisymmetry wrt $k,m$ are with the products of the form $c_{1b}^bc_{b1}^b \equiv -1$ for $2 \leq b \leq 5$. With this, one has $\sum_l c_{jl}^ic_{km}^l = \sum_l 0 = 0$ for $i \neq k,m$ and $\sum_l c_{jl}^kc_{km}^l = \delta_j^1\delta_m^1 \sum_l c_{1l}^kc_{k1}^l = \delta_j^1\delta_m^1c_{1k}^kc_{k1}^k \equiv -\delta_j^1\delta_m^1$ which is invariant wrt $k$. Therefore the algebra satisfies the requirements. One can indeed check and see that $[y,[z,v]] = a(y,v)z - a(y,z)v$ where $a(y,z) = a(y^ie_i,z^je_j) = -y^1z^1$.
\end{example}

It is obvious from Example 43 and 44 above that the criterion $\ad_y\ad_z(v) \in \spann(z,v)$ need not imply the criterion $\ad_y(v) \in \spann(y,v)$. However, the latter does entail the former. Suppose $\mathfrak{g}$ has $\ad_y(v) \in \spann(y,v)$ for all $y,v \in \mathfrak{g}$. Then by Proposition 38 we have the linear functional $l \in \mathfrak{g}^*$ wrt which $\ad_y(v) = l(y)v - l(v)y$. By defining $a(y,z) = -l(y)l(z)$, we then get $\ad_y\ad_z(v) = a(y,v)z - a(y,z)v$. A more interesting question is this: What is the relationship between the criteria $\ad_y\ad_z(v) \in \spann(z,v)$ and $\ad_y^2(v) \in \spann(y,v)$? Clearly the former implies the latter by setting $y := z$. But does the latter imply the former? Indeed it does, by the following result:

\begin{proposition}
Suppose $\mathfrak{g}$ is a Lie algebra over $\mathbb{R}$ or $\mathbb{C}$. If one has $[y,[y,v]] \in \spann(y,v)$ for all $y,v \in \mathfrak{g}$ then one must have $[y,[z,v]] \in \spann(z,v)$ for all $y,z,v \in \mathfrak{g}$.
\end{proposition}

\begin{proof}
The map $(y,z,v) \mapsto [y,[z,v]]$ is trilinear so one has the identity $[y+z,[y+z,v]] = [y,[y,v]] + [y,[z,v]] + [z,[y,v]] + [z,[z,v]]$ meaning:
\begin{equation}
[y,[z,v]] + [z,[y,v]] = [y+z,[y+z,v]] - [y,[y,v]] - [z,[z,v]]
\end{equation}
By Lemma 32, we know that $[y,[y,v]] = a(y,v)y - a(y,y)v$ where $a(y,v)$ is a symmetric, bilinear form. This then leads to $[y+z,[y+z,v]] = a(y+z,v)(y+z) - a(y+z,y+z)v = a(y,v)y + a(y,v)z + a(z,v)y + a(z,v)z - a(y,y)v - a(y,z)v - a(z,y)v - a(z,z)v = [y,[y,v]] + [z,[z,v]] + (a(y,v)z - a(y,z)v) + (a(z,v)y - a(z,y)v)$. Define $\Lambda(y,z,v) = a(y,v)z - a(y,z)v$. This then gives:
\begin{equation}
\Lambda(y,z,v) + \Lambda(z,y,v) = [y+z,[y+z,v]] - [y,[y,v]] - [z,[z,v]]
\end{equation}
Naturally, we must then have: $[y,[z,v]] + [z,[y,v]] = \Lambda(y,z,v) + \Lambda(z,y,v)$. Define $D(y,z,v) = [y,[z,v]] - \Lambda(y,z,v)$. Then $D(y,z,v) = -D(z,y,v)$. Since both $[y,[z,v]] = -[y,[v,z]]$ and $\Lambda(y,z,v) = -\Lambda(y,v,z)$, we must also have $D(y,z,v) = -D(y,v,z)$.

Clearly $[y,[z,v]] + [v,[y,z]] + [z,[v,y]] = 0$. Observe that $\Lambda(y,z,v) + \Lambda(v,y,z) + \Lambda(z,v,y) = a(y,v)z - a(y,z)v + a(v,z)y - a(v,y)z + a(z,y)v - a(z,v)y = 0 + 0 + 0 = 0$. As a result: $D(y,z,v) + D(v,y,z) + D(z,v,y) = 0$. However, notice that $D(y,z,v) = (-1)D(y,v,z) = (-1)^2D(v,y,z) = D(v,y,z)$ and thus $D(v,y,z) = D(z,v,y)$. This then gives $D(y,z,v) + D(v,y,z) + D(z,v,y) = 3D(y,z,v) = 0$ meaning $D(y,z,v) = 0$ and so $[y,[z,v]] = \Lambda(y,z,v) = a(y,v)z - a(y,z)v$.
\end{proof}

So, as it turns out, Proposition 41 is a precise characterization of those Lie algebras with bi-invariant isotropy. While we are only concerned with fields such as $\mathbb{R}$ or $\mathbb{C}$, it is worth wondering how these relations change in finite fields. For example, over $\mathbb{F}_3$ we no longer have $[y,[y,v]] \in \spann(y,v)$ implying $[y,[z,v]] \in \spann(z,v)$. Observe:

\begin{example}
Denote $\mathfrak{b}$ to be the Lie algebra on $\mathbb{F}_3^7$ for which one has the structure constants $c_{12}^4 = c_{13}^5 = c_{23}^6 = c_{16}^7 = c_{52}^7 = c_{34}^7 = 1$ wrt the basis $\lbrace e_i \rbrace$. See that the only cases of $c_{jl}^ic_{km}^l \neq 0$ to be found up to antisymmetry wrt $k,m$ are with the products of the form $c_{16}^7c_{23}^6 = 1 \ , \ c_{25}^7c_{13}^5 = -1 \ , \ c_{34}^7c_{12}^4 = 1$. See that $[e_3,[e_1,e_2]] = [e_3,e_4] = e_7 \notin \spann(e_1,e_2)$ and so $\mathfrak{b}$ breaks the criterion $\ad_y\ad_z(v) \in \spann(z,v)$. However, see that $[y,[y,v]] = c_{jl}^ic_{km}^ly^jy^kv^me_i = c_{16}^7c_{23}^6y^1(y^2v^3 - y^3v^2)e_7 + c_{25}^7c_{13}^5y^2(y^1v^3 - y^3v^1)e_7 + c_{34}^7c_{12}^4y^3(y^1v^2 - y^2v^1)e_7 = (y^1y^2v^3 - y^1y^3v^2 - y^2y^1v^3 + y^2y^3v^1 + y^3y^1v^2 - y^3y^2v^1)e_7 = 0 \cdot e_7 \equiv 0 \in \spann(y,v)$, so $\mathfrak{b}$ satisfies the criterion $\ad_y^2(v) \in \spann(y,v)$.
\end{example}

\begin{remark}
The reason why we must take $\mathfrak{b}$ of Example 46 over $\mathbb{F}_3$ instead of $\mathbb{R}$ or $\mathbb{C}$ is because its bracket only satisfies the Jacobi identity when the characteristic of the field is 3. Observe that $[y,[z,v]] = (y^1z^2v^3 + y^2z^3v^1 + y^3z^1v^2 - y^1z^3v^2 - y^2z^1v^3 - y^3z^2v^1)e_7$ and so $[y,[z,v]] + [v,[y,z]] + [z,[v,y]] = 3 \cdot [y,[z,v]]$ which is zero iff you are working over $\mathbb{F}_3$. 
\end{remark}

Other algebras worth inspecting for bi-invariant isotropy are the semisimple Lie algebras. These should particularly come to mind if you've studied representation theory. Recall the following definitions:

\begin{definition}
A subspace $I$ of the Lie algebra $\mathfrak{g}$ is said to be an ''ideal'' of $\mathfrak{g}$ if for all $x \in I$ and $y \in \mathfrak{g}$ one has $[x,y] \in I$. See that $I$ automatically constitutes a Lie subalgebra.
\end{definition}

\begin{definition}
A Lie algebra $\mathfrak{g}$ is said to be ''simple'' if it is nonabelian and an ideal $I$ of $\mathfrak{g}$ can only be $\lbrace 0 \rbrace$ or $\mathfrak{g}$ itself. A Lie algebra $\mathfrak{g}$ is said to be ''semisimple'' if it is the direct sum of simple Lie algebras, that is $\mathfrak{g} \cong \mathfrak{g}_1 \oplus ... \oplus \mathfrak{g}_k$ where each $\mathfrak{g}_i$ is a simple Lie algebra. 
\end{definition}

\begin{remark}
If a Lie algebra $\mathfrak{g}$ is semisimple, then by the Cartan criterion its Killing form $B(x,y)$ must be nondegenerate. This means that $B(y,y) \not \equiv 0$.
\end{remark}

We will consider first the complex semisimple Lie algebras. This is because those Lie algebras have tooling built for their classification which we will exploit to determine which of them has bi-invariant isotropy. To set up this tooling, we define the following:

\begin{definition}
The ''lower central series'' $(\mathfrak{g}_k)_k$ of a Lie algebra $\mathfrak{g}$ is defined by the sequence $\mathfrak{g}_{k+1} := [\mathfrak{g},\mathfrak{g}_k]$ where $\mathfrak{g}_0 := \mathfrak{g}$. The algebra $\mathfrak{g}$ is said to be ''nilpotent'' if its lower central series eventually vanishes. 
\end{definition}

\begin{definition}
Take a subalgebra $\mathfrak{h}$ of the Lie algebra $\mathfrak{g}$. The ''normalizer'' of $\mathfrak{h}$ is given by $X_\mathfrak{h} = \lbrace x \in \mathfrak{g} \ \vert \ [x,\mathfrak{h}] \subseteq \mathfrak{h} \rbrace$. Think of it as the largest subspace to which $\mathfrak{h}$ is an ideal. The subalgebra $\mathfrak{h}$ is called a ''Cartan subalgebra'' if $\mathfrak{h} = X_\mathfrak{h}$ and $\mathfrak{h}$ is nilpotent.
\end{definition}

Equipped with this subalgebra, we then have the following lemma:

\begin{lemma}
$\mathfrak{g}$ is a complex semisimple Lie algebra with Cartan subalgebra $\mathfrak{h}$. Wrt each $\lambda \in \mathfrak{h}^*$, define the subspace $\mathfrak{g}_\lambda = \lbrace x \in \mathfrak{g} \ \vert \ \forall h \in \mathfrak{h} : \ad_h(x) = \lambda(h)x \rbrace$. Further define $\Phi = \lbrace \lambda \in \mathfrak{h}_0^* \ \vert \ \mathfrak{g}_\lambda \neq \lbrace 0 \rbrace \rbrace$ where $\Phi$ is referred to as the ''root system'' of $\mathfrak{g}$ wrt $\mathfrak{h}$. Notice that $\mathfrak{g}_0 = \mathfrak{h}$. This altogether gives the decomposition:
\begin{equation}
\mathfrak{g} = \mathfrak{h} \oplus \bigoplus_{\lambda \in \Phi} \mathfrak{g}_\lambda
\end{equation}
This is said to be the ''root space decomposition'' of $\mathfrak{g}$ wrt $\mathfrak{h}$.
\end{lemma}

\begin{remark}
The concept of Cartan subalgebras and root systems were first introduced by Élie Cartan in his 1894 doctoral thesis \cite{14} for the purposes of continuing and completing the work of Wilhelm Killing in \cite{15} on the classification of complex semisimple Lie algebras. Killing, the namesake of Killing forms, made foundational advances into the study of such algebras, but his work was mired by imprecision and gaps. Cartan rectified these and completed the render. These concepts, particularly root systems, have a broader discussion worth exploring in the representation theory of such algebras. Although we don't touch on it here, as its involvement is ultimately utilitarian, we recommend that the interested reader indulge in Humphreys' introductory text \cite{16}, specifically chapters 2 and 3. 
\end{remark}

It is this specific lemma that allows us to make the following result:

\begin{proposition}
A complex semisimple Lie algebra $\mathfrak{g}$ has bi-invariant isotropy iff the Lie algebra $\mathfrak{g} \cong \mathfrak{sl}_2(\mathbb{C})$.
\end{proposition}

\begin{proof}
Suppose $\mathfrak{g}$ is a complex semisimple Lie algebra with bi-invariant isotropy. From Lemma 53, we have the following decomposition:
\begin{equation*}
\mathfrak{g} = \mathfrak{h} \oplus \bigoplus_{\lambda \in \Phi} \mathfrak{g}_\lambda
\end{equation*}
Now, per each $\lambda \in \Phi$, take any $h \in \mathfrak{h}$ and $v \in \mathfrak{g}_\lambda$ and see that:
\begin{equation}
\lambda(h)^2v = \ad_h^2(v) = a(h,v)h - a(h,h)v
\end{equation}
$v$ and $h$ are naturally linearly independent. So one then has $\lambda(h)^2 = -a(h,h) = \frac{1}{n-1}B(h,h)$. The generality of $\lambda$ implies that for any $\lambda,\alpha \in \Phi$ one must have $\lambda(h)^2 = \alpha(h)^2$ and thus $\lambda(h) = \pm \alpha(h)$ for all $h \in \mathfrak{h}$. This means that the root system $\Phi$ provides for $\mathfrak{g}$ is one dimensional. Within the root system classification of complex semisimple Lie algebras, this requires $\mathfrak{g} \cong \mathfrak{sl}_2(\mathbb{C})$ as a result. This proves the rightward implication.

To prove the leftward implication, we need only check that $\mathfrak{sl}_2(\mathbb{C})$ is bi-invariant isotropic. Take the Chevalley basis, denoted $\lbrace e_1,e_2,e_3 \rbrace$, for $\mathfrak{sl}_2(\mathbb{C})$. Wrt this basis, the structure constants are $c_{12}^3 = 1$, $c_{23}^2 = 2$, $c_{13}^1 = -2$. One has $B(y,v) = B(y^ie_i,v^je_j) = 8y^3v^3 + 4y^1v^2 + 4y^2v^1$ for the Killing form and thus $a(y,v) = -\frac{1}{2}B(y,v) = -4y^3v^3 - 2y^1v^2 - 2y^2v^1$. Direct verification then shows that $[y,[y,v]] = a(y,v)y - a(y,y)v$. This confirms that $\mathfrak{sl}_2(\mathbb{C})$ is bi-invariant isotropic.
\end{proof}

Recall now that we are interested in real, not complex, Lie algebras. What about the real semisimple Lie algebras then? Well, this is where Theorem 35 comes back into play. We have the following definition:

\begin{definition}
Suppose $\mathfrak{g}$ is a real Lie algebra and $\mathfrak{h}$ is a complex Lie algebra. $\mathfrak{h}$ is said to be the ''complexification'' of $\mathfrak{g}$ if one has $\mathfrak{h} \cong \mathfrak{g} \otimes_\mathbb{R} \mathbb{C}$ or equivalently $\mathfrak{h} \cong \mathfrak{g} \oplus i\mathfrak{g}$. Conversely, $\mathfrak{g}$ is called a ''real form'' of $\mathfrak{h}$.
\end{definition}

And then the following result:

\begin{proposition}
$\mathfrak{g}$ is a real Lie algebra with adjoint map $\ad$ and $\mathfrak{h}$ is a complex Lie algebra with adjoint map $\ad^\mathfrak{h}$. Suppose that $\mathfrak{h}$ is the complexification of $\mathfrak{g}$. If $\mathfrak{g}$ has bi-invariant isotropy then $\mathfrak{h}$ has bi-invariant isotropy. In other words, the quality of bi-invariant isotropy is a complexification invariant.
\end{proposition}

\begin{proof}
The adjoint maps $\ad$ and $\ad^\mathfrak{h}$ have the following relation:
\begin{equation}
\ad_{x+iy}^\mathfrak{h}(v+iw) = (\ad_x(v) - \ad_y(w)) + i(\ad_x(w) + \ad_y(v))
\end{equation}
From here, one can show that $\ad_{x+iy}^\mathfrak{h}\ad_{x+iy}^\mathfrak{h} = \alpha(x,y,v,w) + i\alpha(x,y,w,-v)$ where one has $\alpha(x,y,v,w) = \ad_x^2(v) - \ad_x\ad_y(w) - \ad_y\ad_x(w) - \ad_y^2(v)$. Now, suppose that $\mathfrak{g}$ has bi-invariant isotropy. By Theorem 35, we then know that $\ad_y^2(v) \in \spann(y,v)$ for all $y,v \in \mathfrak{g}$. We want to show that $\ad_{x+iy}^\mathfrak{h}\ad_{x+iy}^\mathfrak{h}(v+iw) \in \spann(x+iy,v+iw)$ for all $x+iy,v+iw \in \mathfrak{h}$ as a result. To do this, first notice that $\ad_{x+y}^2 = \ad_x^2 + \ad_y^2 + \ad_x\ad_y + \ad_y\ad_x$. As a result, we have:
\begin{equation}
\alpha(x,y,v,w) = \ad_x^2(v) + \ad_x^2(w) + \ad_y^2(w) - \ad_{x+y}^2(w) - \ad_y^2(v)
\end{equation}
Recall that $\ad_y^2(v) = a(y,v)y - a(y,y)v$ where $a(\cdot,\cdot)$ is a symmetric, bilinear form. We will only need that it is bilinear. Plugging this into the above expression and simplifying gives:
\begin{equation*}
\begin{matrix}
\alpha(x,y,v,w) && = && a(x,v)x - a(x,x)v - a(x,w)y - a(y,w)x
\\
&& && + a(x,y)w + a(y,x)w - a(y,v)y + a(y,y)v
\end{matrix}
\end{equation*}
As a result, one then has:
\begin{equation*}
\begin{matrix}
\alpha(x,y,w,-v) && = && a(x,w)x - a(x,x)w + a(x,v)y + a(y,v)x
\\
&& && - a(x,y)v - a(y,x)v - a(y,w)y + a(y,y)w
\end{matrix}
\end{equation*}
And so, evaluating $\alpha(x,y,v,w) + i\alpha(x,y,w,-v)$ then delivers:
\begin{equation*}
\begin{matrix}
\ad_{x+iy}^\mathfrak{h}\ad_{x+iy}^\mathfrak{h}(v+iw) && = && (a(x,v) + ia(x,w) + ia(y,v) - a(y,w)) \cdot (x + iy)
\\
&& && + (a(y,y) - ia(x,y) - ia(y,x) - a(x,x)) \cdot (v+iw)
\end{matrix}
\end{equation*}
Notice that if we extend $a(\cdot,\cdot)$ from $\mathfrak{g}$ to $\mathfrak{g} \oplus i\mathfrak{g}$ then we have $a(x,v) + ia(x,w) + ia(y,v) - a(y,w) = a(x+iy,v+iw)$ and $a(y,y) - ia(x,y) - ia(y,x) - a(x,x) = -a(x+iy,x+iy)$. With this, the above then becomes:
\begin{equation}
\ad_{x+iy}^\mathfrak{h}\ad_{x+iy}^\mathfrak{h}(v+iw) = a(x+iy,v+iw) \cdot (x+iy) - a(x+iy,x+iy) \cdot (v+iw)
\end{equation}
Demonstrating that $\ad_{x+iy}^\mathfrak{h}\ad_{x+iy}^\mathfrak{h}(v+iw) \in \spann(x+iy,v+iw)$ for arbitrary $x+iy,v+iw \in \mathfrak{h}$. Therefore, by Theorem 35, $\mathfrak{h}$ has bi-invariant isotropy.
\end{proof}

This allows us to say the following: If a real semisimple Lie algebra $\mathfrak{g}$ has bi-invariant isotropy, then its complexification $\mathfrak{h}$ must also have bi-invariant isotropy. This means that $\mathfrak{g}$ must be a real form of $\mathfrak{sl}_2(\mathbb{C})$, making it either $\mathfrak{sl}_2(\mathbb{R})$ or $\mathfrak{su}_2$. Under the Mubarakzyanov classification, the Lie algebras $\mathfrak{sl}_2(\mathbb{R})$ and $\mathfrak{su}_2$ correspond to $\mathfrak{g}_{3,6}$ and $\mathfrak{g}_{3,7}$. Refer to the tables in Example 36, and see that both of these have been verified to be bi-invariant isotropic. 

\begin{remark}
We can see this result directly in the following fashion. Recall that $\mathfrak{su}_2$ can be identified with $\mathbb{R}^3$ equipped with the cross product. Wrt this cross product, we have the identity: $y \times (z \times v) = (y \cdot v)z - (y \cdot z)v \in \spann(z,v)$, so setting $z = y$ then demonstrates bi-invariant isotropy. Notice that $\mathfrak{su}_2$ is characterized by Proposition 41. The verification of $\mathfrak{sl}_2(\mathbb{R})$ follows the exact same computations as our verification of $\mathfrak{sl}_2(\mathbb{C})$. 
\end{remark}

\begin{remark}
As one can see, very few semisimple Lie algebras, real or complex, have bi-invariant isotropy. So, as a quality, it is something very incongruent with semisimplicity. It is worth wondering whether this remains the case over other fields. 
\end{remark}

The results above give a clear example of how a theorem such as Theorem 35 may be useful. We are able to narrow down in a clean and succinct manner those semisimple Lie algebras which may have bi-invariant isotropy, and then prove that they are indeed bi-invariant isotropic. In the complex case, this is done by a dimension restriction. In the real case, this is done by passing to the complex case. Having a span condition that is not just necessary but sufficient is significant, and makes the quality of bi-invariant isotropy much more tangible.

\begin{remark}
We say that a spray $\mathbb{G}$ has ''positive'' or ''negative'' curvature when its Ricci curvature $\text{Ric}(y)$ is necessarily positive or negative respectively. When does the bi-invariant spray $\mathbb{G}_0$ have positive or negative curvature? We have $R_y(v) = -\frac{1}{4}\ad_y^2(v)$ and thus $\text{Ric}(y) = \tr(R_y) = -\frac{1}{4}B(y,y)$ at the real Lie algebra $\mathfrak{g}$. Therefore $\mathbb{G}_0$ has positive curvature when the Killing form is negative definite and negative curvature when the Killing form is positive definite. A negative or positive definite Killing form is always nondegenerate, and so $\mathfrak{g}$ must be real semisimple. With some work, one can show that $B$ positive definite implies $\mathfrak{g} \equiv 0$. And so $\mathbb{G}_0$ must have positive curvature. In this case, $B$ is negative definite and so $\mathfrak{g}$ must be ''compact'' by definition. $\mathfrak{g}$ being compact means that we have a compact Lie group $G$ st $\mathfrak{g} = T_eG$. Turned around, this tells us that the $\mathbb{G}_0$ of compact $G$ must have positive curvature. $\mathbb{G}_0$ has positive and isotropic curvature iff $\mathfrak{g} \cong \mathfrak{su}_2$. This occurs when $G = S^3$ for example.
\end{remark}

\subsection{The Case of Abelian Isotropy}
Now we turn to the other extremity of left invariant isotropy, which is the case of abelian isotropy. This case only considers those Lie algebras $\mathfrak{g}$ whose structure constants vanish, that is $c_{jk}^i \equiv 0$. This sort of Lie algebra is essentially a notation for $\mathbb{R}^n$.  Examples of Lie groups with such Lie algebras are prominently found with the abelian Lie groups, such as $\mathbb{R}^n$ or $\mathbb{T}^n$ or their product $\mathbb{R}^n \times \mathbb{T}^m$. One can think of this case as the study of left invariant isotropy on this sort of Lie group. Recall that in the abelian case, the expression of the Riemann curvature operator $R_y(v)$ within $\mathfrak{g}$ wrt $\eta$ simplifies down to:
\begin{equation}
R_y(v) = DN(y,v,\eta(y)) - N(y,N(y,v))
\end{equation}
We say that the abelian $\mathfrak{g}$ wrt $\eta$ has ''abelian isotropy'' or is ''abelian isotropic'' if this curvature operator $R_y(v)$ is isotropic. Choose a basis $\lbrace e_i \rbrace$ for $\mathfrak{g}$. This gives $R_y(v) = R_k^i(y)v^ke_i$ and $\eta(y) = h^i(y)e_i$. Wrt this basis, we have the following pde for finding $R_k^i(y)$:
\begin{equation}
R_k^i(y) = \frac{1}{2}h_{y^jy^k}^i(y)h^j(y) - \frac{1}{4}h_{y^j}^i(y)h_{y^k}^j(y)
\end{equation}

\begin{remark}
Notice that $4R_k^i(y)$ gives coefficients identical to those of the Riemann curvature operator of the spray $\mathbb{G} = y^i\frac{\partial}{\partial x^i} - 2h^i(y)\frac{\partial}{\partial y^i}$. This coincidence makes sense as in the case of $G = \mathbb{R}^n$, a left invariant spray must be translation invariant and so would take on precisely this form.
\end{remark}

Recall that wrt a left invariant spray $\mathbb{G} = \mathbb{G}_0 - \mathbb{H}^i\frac{\partial}{\partial u^i}$, the spray vector field $\eta(y) = h^i(y)e_i$ is determined by $h^i(y) := \mathbb{H}^i(e,y)$. In this sense, $\eta(y)$ also determines the left invariant spray. Given any choice of $\eta(y) = h^i(y)e_i$, we set $\mathbb{H}^i(e,y) := h^i(y)$ and then extend to the rest of $TG_0$ by acting with $\tilde{L}_g$ to then define $\mathbb{G}$. For the abelian case, we use this fact to justify our focus being fixed on $\eta(y)$. We ask: For what $\eta(y)$ is $R_y(v)$ isotropic?

When considering $\eta(y) = h^i(y)e_i$, a healthy first assumption to make is that $h^i(y)$ is a polynomial. Since $h^i(y)$ is second degree positively homogeneous, it must be of the form $h^i(y) = s_{jk}^iy^jy^k$ wrt some constants $s_{jk}^i$. We can package this more neatly by defining $s^i(x,y) = s_{jk}^ix^jy^k$ wrt which we write $h^i(y) = s^i(y,y)$. However, notice that $s^i(x,y)$ is bilinear, and $s(x,y) = s^i(x,y)e_i$ is a bilinear operator on $\mathfrak{g}$. Denote this operator with $\star$ st $s(x,y) = x \star y$. We can then write $\eta(y) = s(y,y) = y \star y$. The polynomial assumption and its consequences are what we call the ''operator ansatz'' and it will be the basis for our study of abelian and left invariant isotropy in this paper. 

Wrt $\eta(y) = y \star y$, we deduce that:
\begin{equation*}
R_y(v) = \frac{1}{2}((y \star y) \star v) + \frac{1}{2}(v \star (y \star y)) - \frac{1}{4}(y \star (y \star v)) - \frac{1}{4}(y \star (v \star y)) - \frac{1}{4}((y \star v) \star y) - \frac{1}{4}((v \star y) \star y)
\end{equation*}
The operator $\star$ on $\mathfrak{g}$ entails the algebra $(\mathfrak{g},\star) = (\mathbb{R}^n,+,\star)$. At this moment, we assume only that $\star$ is bilinear. We do not assume that is associative, nor that it is commutative. By applying more assumptions, we simplify the expression for $R_y(v)$ above. This allows us to make conclusions concerning abelian isotropy. The first of these assumptions is the following:

\begin{proposition}
Suppose $\star$ is associative. Then $\star$ entails its own Lie bracket $[\cdot,\cdot]_\star$ on $\mathfrak{g}$ by way of $[x,y]_\star = x \star y - y \star x$. Wrt this, one has $R_y(v) = \frac{1}{4}[y,[y,v]_\star]_\star$, and so $R_y$ is isotropic iff $(\mathfrak{g},[\cdot,\cdot]_\star)$ has bi-invariant isotropy. 
\end{proposition}

\begin{proof}
When $\star$ is associative, the expression for $R_y(v)$ simplifies down to $R_y(v) = \frac{1}{4}(y \star y \star v) - \frac{1}{2}(y \star v \star y) + \frac{1}{4}(v \star y \star y)$. This then becomes: $R_y(v) = \frac{1}{4}(y \star y \star v - y \star v \star y) - \frac{1}{4}(y \star v \star y - v \star y \star y) = \frac{1}{4}y \star [y,v]_\star - \frac{1}{4}[y,v]_\star \star y = \frac{1}{4}[y,[y,v]_\star]_\star$. The result then follows.
\end{proof}

Next suppose that $\star$ is commutative, making $(\mathfrak{g},\star)$ a commutative algebra. In this case, we have $R_y(v) = (y \star y) \star v - y \star (y \star v)$. Clearly $R_y \equiv 0$ if $\star$ is also associative so suppose that it is nonassociative. Define $L_x(y) = x \star y$. This then gives $R_y(v) = L_{y \star y}(v) - L_yL_y(v)$. For commutative algebras, we have the following construct:

\begin{definition}
The ''trace form'' of a commutative algebra $(\mathfrak{g},\star)$ is given by $T(x,y) = \tr(L_xL_y)$. It is to commutative algebras as the Killing form is to Lie algebras.
\end{definition}

With this construct, we can evaluate the trace of $R_y$ as so: $\tr(R_y) = \tr(L_{y \star y}) - T(y,y)$ and so $R(y) = \frac{1}{n-1}(\tr(L_{y \star y}) - T(y,y))$. Now, all we have supposed of $(\mathfrak{g},\star)$ is that it is a nonassociative commutative algebra. We can further suppose that it has a multiplicative (that is $\star$) identity element $e$. We can also further suppose that its trace form is ''invariant'' meaning $T(x \star z,y) = T(x,z \star y)$ for any $x,y,z \in \mathfrak{g}$. But we should not suppose both, by the following result:

\begin{proposition}
Suppose $\star$ is commutative, nonassociative, has identity $e$ and invariant trace form $T$. Then $\tr(R_y) \equiv 0$ meaning $R_y$ is isotropic iff $R_y \equiv 0$. 
\end{proposition}

\begin{proof}
When we have both an invariant $T$ and identity $e$, we can accomplish the following maneuver: $\tr(L_{y \star y}) = \tr(L_eL_{y \star y}) = T(e,y \star y) = T(y,y)$, and so: $(n-1) \cdot R(y) = \tr(R_y) = \tr(L_{y \star y}) - T(y,y) = T(y,y) - T(y,y) = 0$. Therefore $R_y$ is isotropic iff $R_k^i = R \delta_k^i - \frac{1}{2}R_{y^k}y^i$ iff $R_k^i \equiv 0$ iff $R_y \equiv 0$.
\end{proof}

So if we want to find examples of abelian isotropy with commutative algebras and avoid triviality, then we must choose between either having an invariant trace form or having an identity. Ordinarily, we will assume a lack of multiplicative identity. Much of commutative algebra theory assumes associativity and identity, both of which we disqualify. This leads us to consider rather exotic sorts of algebras. One such sort of algebra that is particularly conducive to abelian isotropy is the metrized commutative algebra. It is defined as so:

\begin{definition}
An algebra $(\mathfrak{g},\star,h)$ is a ''metrized commutative algebra'' if $\star$ is a commutative bilinear operator on $\mathfrak{g}$ and $h$ is a nondegenerate symmetric bilinear form on $\mathfrak{g}$ that is invariant wrt $\star$, that is: $h(x \star y,z) = h(x,y \star z)$ for all $x,y,z \in \mathfrak{g}$. For our purposes, $\star$ will be nonassociative and $h$ will be positive definite. When $h$ is positive definite, $(\mathfrak{g},\star,h)$ is said to be a ''Euclidean'' metrized commutative algebra. 
\end{definition}

Referring to the work of \cite{17}, we define the following quantity for $(\mathfrak{g},\star,h)$:

\begin{definition}
The ''sectional nonassociativity'' $K(y,v)$ of a $h$-nondegenerate subspace given by $\spann(y,v) \subseteq \mathfrak{g}$ is defined by taking:
\begin{equation}
K(y,v) = \frac{h(y \star y,v \star v) - h(y \star v,v \star y)}{h(y,y)h(v,v) - h(y,v)^2}
\end{equation}
\end{definition}
The sectional nonassociativity of a metrized commutative algebra is a direct analogy of the sectional curvature one would find in a Riemannian geometry. In fact, this can be made clearer with the following observations: Recall that $R_y(v) = (y \star y) \star v - y \star (y \star v)$. See that $h(R_y(v),v) = h((y \star y) \star v,v) - h(y \star (y \star v),v) = h(y \star y, v \star v) - h(y \star v, v \star y)$. And so, one may then write:
\begin{equation}
K(y,v) = \frac{h(R_y(v),v)}{h(y,y)h(v,v) - h(y,v)^2}
\end{equation}
Which is clearly a transplant of the sectional curvature formula from Riemannian geometry. Recall that constant sectional curvature implies isotropic curvature for the geodesic spray. So then does constant sectional nonassociativity imply abelian isotropy for the metrized commutative algebra? Indeed it does, by the following theorem:

\begin{theorem}
If $K(y,v)$ is constant, then $(\mathfrak{g},\star,h)$ has abelian isotropy.
\end{theorem}

\begin{proof}
Suppose that for some constant $\kappa$ one has $K(y,v) \equiv \kappa$. This then means that:
\begin{equation*}
h(R_y(v),v) = \kappa h(y,y)h(v,v) - \kappa h(y,v)^2
\end{equation*} 
We can write $h(y,v) = h_{ij}y^iv^j$ for which $h_{ij} = h_{ji}$ and the matrix $[h_{ij}]_{i,j}$ is invertible. Expanding out the lhs gives: $h(R_y(v),v) = \sum_{i,l,m} h_{il}R_m^i(y)v^mv^l$. Expanding out the rhs gives: 
\begin{equation*}
\begin{matrix}
\kappa h(y,y)h(v,v) - \kappa h(y,v)^2 && = && \kappa \sum_{i,j,l,m} ((h_{ij}y^iy^j)(h_{lm}v^lv^m) - (h_{ij}y^iv^j)(h_{lm}y^lv^m))
\\
&& = && 
\kappa \sum_{i,j,l,m} h_{ij}h_{lm}y^iy^jv^lv^m - h_{ij}h_{lm}y^iy^lv^jv^m
\\
&& = && \kappa \sum_{i,j,l,m} (h_{ij}h_{lm} - h_{il}h_{jm})y^iy^jv^lv^m
\end{matrix}
\end{equation*}
Put together, one now has: $\sum_{l,m}(\sum_i h_{il}R_m^i(y) - \kappa \sum_{i,j} (h_{ij}h_{lm} - h_{il}h_{jm})y^iy^j)v^lv^m \equiv 0$. Denote $C_{lm} = \sum_i h_{il}R_m^i(y)$ and $B_{lm} := \kappa \sum_{i,j} (h_{ij}h_{lm} - h_{il}h_{jm})y^iy^j$. One then has $C_{lm} + C_{ml} = B_{lm} + B_{ml}$. See that $B_{lm} = B_{ml}$. Furthermore, since $R_y = L_{y \star y} - L_y^2$ is self adjoint due to $h$'s invariance, one must have $C_{lm} = C_{ml}$ as well. Therefore $C_{lm} = B_{lm}$ as a result. This equality is given by the matrix equation:
\begin{equation*}
\begin{bmatrix}
h_{li}
\end{bmatrix}_{l,i}
\begin{bmatrix}
R_m^i(y)
\end{bmatrix}_{i,m}
=
\begin{bmatrix}
B_{lm}
\end{bmatrix}_{l,m}
\end{equation*}
The matrix $[h_{li}]_{l,i}$ has an inverse which we denote by $[h^{li}]_{l,i}$. Apply this inverse as so:
\begin{equation*}
\begin{bmatrix}
R_m^i(y)
\end{bmatrix}_{i,m}
=
\begin{bmatrix}
h^{il}
\end{bmatrix}_{i,l}
\begin{bmatrix}
B_{lm}
\end{bmatrix}_{l,m}
\end{equation*}
To get that: $R_m^i(y) = \sum_l h^{il}B_{lm} = \kappa \sum_{l,p,q} (h^{il}h_{pq}h_{lm} - h^{il}h_{pl}h_{qm})y^py^q = \kappa \sum_{p,q} \delta_m^ih_{pq}y^py^q - \delta_p^ih_{qm}y^py^q = \delta_m^i \sum_{p,q} \kappa h_{pq}y^py^q - y^i \sum_{q} \kappa h_{qm}y^q$. Therefore $R_y(v) = \kappa h(y,y)v - \kappa h(y,v)y$. Since $h(y,v)$ is symmetric and bilinear, it must be that $R_y(v)$ is isotropic.
\end{proof}

Through this theorem, those metrized commutative algebras with constant sectional nonassociativity gives us our desired instances of abelian isotropy. We refer to Section 5 in \cite{17} for examples of such algebras, beginning with the following:

\begin{example}
Consider $\mathbb{R}^n$ for which $n \geq 2$ wrt the basis $\lbrace e_i \rbrace$. We have on it the Hadamard product $x \circ y = x^iy^ie_i$ and the length functional $l(x) = \sum_i x^i$. Define the bilinear operator $x \star y = \frac{n+1}{n-1}x \circ y - \frac{1}{n-1}(l(x)y + l(y)x)$. Clearly $(\mathbb{R}^n,\star)$ is a commutative algebra. The trace form of this commutative algebra is given by $T(x,y) = \frac{n+1}{n-1}l(x \circ y) - \frac{1}{n-1}l(x)l(y)$. Clearly $T$ is symmetric. It is also bilinear as $l$ is linear and $\circ$ is a bilinear operator. Suppose there is some $x$ for which $T(x,y) = 0$ for all $y$. Per each $i$, one has $T(x,e_i) = \frac{n+1}{n-1}l(x \circ e_i) - \frac{1}{n-1}l(x)l(e_i) = \frac{n+1}{n-1}x^i - \frac{1}{n-1}l(x) = 0$ and so $x^i = \frac{1}{n+1}l(x)$. This implies that $x = \frac{1}{n+1}l(x)e_i$ and thus that $l(x) = \frac{n}{n+1}l(x)$. This of course requires $l(x) = 0$ and thus $x^i = 0$ making $x = 0$ as a result. Therefore $T$ is nondegenerate. Now take some $x \neq 0$ and consider $T(x,x) = \frac{n+1}{n-1}l(x \circ x) - \frac{1}{n-1}l(x)l(x)$. See that $T(x,x) > 0$ iff $(n+1)l(x \circ x) > l(x)l(x)$ iff $(n+1)\sum_i x^ix^i > \sum_{i,j} x^ix^j$. Since $\sum_{i,j}x^ix^j = \sum_i x^ix^i + \sum_{i \neq j} x^ix^j$ and $(\sum_i x^i)^2 = \sum_i x^ix^i + \sum_{i \neq j} x^ix^j$, we can write: $\sum_{i \neq j}x^ix^j = (\sum_ix^i)^2 - \sum_ix^ix^i$. This makes the desired inequality into: $(n+1) \sum_i x^ix^i > (\sum_ix^i)^2$. Both sides are positive so equivalently: $\vert\sum_i x^i\vert = \sqrt{(\sum_i x^i)^2} < \sqrt{n+1}\sqrt{\sum_i x^ix^i}$. We know that $\vert\sum_i x^i\vert \leq \sum_i \vert x^i\vert \leq \sqrt{n}\sqrt{\sum_ix^ix^i}$ and $\sqrt{n}\sqrt{\sum_ix^ix^i} < \sqrt{n+1}\sqrt{\sum_ix^ix^i}$ precisely because $x \neq 0$. Thus the desired inequality holds, making $T$ positive definite. It is also invariant since:
\begin{equation*}
\begin{matrix}
T(x \star y,z) && = && \frac{1}{(n-1)^2} \ ( \ (n+1)^2l(x \circ y \circ z) - (n+1)(l(x)l(y \circ z)
\\
&& &&  + l(y)l(x \circ z) + l(z)l(x \circ y)) + 2l(x)l(y)l(z) \ )
\end{matrix}
\end{equation*}
And is thus symmetric wrt $x,y,z$. This all means that $T$ is a metric on $\mathbb{R}^n$, wrt which we define $(\mathbb{R}^n,\star,T)$ to be a metrized commutative algebra. For this algebra, we have:
\begin{equation*}
R_y(v) = \frac{1}{(n-1)^2} \ ( \ (l(y)^2 - (n+1)l(y \circ y))v + ((n+1)l(y \circ v) - l(y)l(v))y \ )
\end{equation*}
It is not too hard to then see that:
\begin{equation}
R_y(v) = -\frac{1}{n-1}T(y,y)v + \frac{1}{n-1}T(y,v)y
\end{equation}
Which makes $(\mathbb{R}^n,\star,T)$ abelian isotropic. 
\end{example}

Next we consider the following parametrized family of metrized commutative algebras:

\begin{example}
For some $0 \leq \varepsilon < \infty$, define the commutative algebra $(\mathbb{R}_\varepsilon^3,\star)$ wrt the basis $\lbrace e_1,e_2,e_3 \rbrace$ st $\star$ is given by the identities:
\begin{equation}
\begin{matrix}
e_1 \star e_1 & = & e_1 && , && e_1 \star e_2 = (\frac{1}{2}-\varepsilon)e_2
\\
e_2 \star e_2 & = & (\frac{1}{2}-\varepsilon)e_1 && , && e_2 \star e_3 = 0
\\
e_3 \star e_3 & = & (\frac{1}{2}+\varepsilon)e_1 && , && e_1 \star e_3 = (\frac{1}{2}+\varepsilon)e_3
\end{matrix}
\end{equation}
For some $x = x^ie_i$, this then gives:
\begin{equation}
L_x = 
\begin{bmatrix}
x^1 && (\frac{1}{2}-\varepsilon)x^2 && (\frac{1}{2}+\varepsilon)x^3 
\\
(\frac{1}{2}-\varepsilon)x^2 && (\frac{1}{2}-\varepsilon)x^1 && 0 
\\
(\frac{1}{2}+\varepsilon)x^3 && 0 && (\frac{1}{2}+\varepsilon)x^1
\end{bmatrix}
\end{equation}
And so, one has:
\begin{equation*}
x \star y = (x^1y^1 + (\frac{1}{2}-\varepsilon)x^2y^2 + (\frac{1}{2}+\varepsilon)x^3y^3)e_1 + (\frac{1}{2}-\varepsilon)(x^1y^2 + x^2y^1)e_2 + (\frac{1}{2} + \varepsilon)(x^1y^3 + x^3y^1)e_3
\end{equation*}
Define the metric $h(x,y) = x^iy^i$ on $\mathbb{R}_\varepsilon^3$. The above then allows us to write:
\begin{equation*}
h(x \star y,z) = x^1y^1z^1 + (\frac{1}{2}-\varepsilon)(x^2y^2z^1 + x^2y^1z^2 + x^1y^2z^2) + (\frac{1}{2}+\varepsilon)(x^3y^3z^1 + x^3y^1z^3 + x^1y^3z^3)
\end{equation*}
The symmetry of which demonstrates that $h$ is an invariant metric and thus that $(\mathbb{R}_\varepsilon^3,\star,h)$ is a metrized commutative algebra. One then has the following matrix form for $R_y(v)$:
\begin{equation}
R_y = L_{y \star y} - L_y^2 = (\frac{1}{4} - \varepsilon^2)
\begin{bmatrix}
y^2y^2 + y^3y^3 && -y^1y^2 && -y^1y^3 
\\
-y^2y^1 && y^1y^1 + y^3y^3 && -y^2y^3
\\
-y^3y^1 && -y^3y^2 && y^1y^1 + y^2y^2
\end{bmatrix}
\end{equation}
See that $R(y) = (\frac{1}{4}-\varepsilon^2)h(y,y)$. A quick inspection shows that $R_k^i(y) = R(y)\delta_k^i - \frac{1}{2}y^iR_{y^k} = (\frac{1}{4} - \varepsilon^2)(h(y,y)\delta_k^i - y^ih_{kj}y^j)$ and thus that $R_y(v) = (\frac{1}{4} - \varepsilon^2) \cdot (h(y,y)v - h(y,v)y)$, making it isotropic. Therefore $(\mathbb{R}_\varepsilon^3,\star,h)$ has abelian isotropy for every choice of $0 \leq \varepsilon < \infty$.
\end{example}

It should be obvious from these examples that metrized commutative algebras are very much a natural domain for abelian isotropy. This is owed in large part to the analogy of sectional curvature that exists through the sectional nonassociativity.

\subsection{The Case of Left Invariant Isotropy}
Having addressed the extremities, we now turn to the intermedium: The case of left invariant isotropy. Just as the scope of left invariant sprays is wide, so too is the scope of left invariant isotropy. We present here a specific case of that isotropy, created by an application of the operator ansatz we established in the previous section.

Suppose $\mathfrak{g}$ is a Lie algebra equipped with a nontrivial bracket $[\cdot,\cdot]$ and a bilinear operator $\star$. Denote $s(x,y) = x \star y$ and set $\eta(y) = s(y,y)$ as before. Recall that, for the left invariant case, we are handling the full expression for $R_y$ which is:
\begin{equation}
R_y(v) = DN(y,v,\eta(y)) - N(y,N(y,v)) + N(y,[y,v]) - [y,N(y,v)]
\end{equation}
Applying $\eta(y)$ as given above, we deduce the following identities:
\begin{equation*}
\begin{matrix}
N(y,v) && = && \frac{1}{2}D\eta(y,v) - \frac{1}{2}[y,v] 
\\
&& = && \frac{1}{2}s(y,v) + \frac{1}{2}s(v,y) - \frac{1}{2}[y,v]
\vspace{3mm}
\\
DN(y,v,\eta(y)) && = && \frac{d}{dt}N(y+t\eta(y),v)\vert_{t = 0} 
\\
&& = && \frac{1}{2}s(s(y,y),v) + \frac{1}{2}s(v,s(y,y)) - \frac{1}{2}[s(y,y),v]
\vspace{3mm}
\\
N(y,N(y,v)) && = && \frac{1}{4}s(y,s(y,v)) + \frac{1}{4}s(y,s(v,y)) - \frac{1}{4}s(y,[y,v]) 
\\
&& && +\frac{1}{4}s(s(y,v),y) + \frac{1}{4}s(s(v,y),y) - \frac{1}{4}s([y,v],y)
\\
&& && -\frac{1}{4}[y,s(y,v)] - \frac{1}{4}[y,s(v,y)] + \frac{1}{4}[y,[y,v]]
\vspace{3mm}
\\
N(y,[y,v]) && = && \frac{1}{2}s(y,[y,v]) + \frac{1}{2}s([y,v],y) - \frac{1}{2}[y,[y,v]]
\vspace{3mm}
\\
[y,N(y,v)] && = && \frac{1}{2}[y,s(y,v)] + \frac{1}{2}[y,s(v,y)] - \frac{1}{2}[y,[y,v]]
\end{matrix}
\end{equation*}
Putting these together and expressing $s(\cdot,\cdot)$ in terms of $\star$ give the following formula for $R_y$:
\begin{equation}
\begin{matrix}
R_y(v) && = && 
\frac{1}{2}((y \star y) \star v) + \frac{1}{2}(v \star (y \star y)) - \frac{1}{4}(y \star (y \star v))
\\
&& && -\frac{1}{4}(y \star (v \star y)) - \frac{1}{4}((y \star v) \star y) - \frac{1}{4}((v \star y) \star y)
\vspace{3mm}
\\
&& && +\frac{3}{4}(y \star [y,v]) + \frac{3}{4}([y,v] \star y) -\frac{1}{2}[y \star y,v] - \frac{1}{4}[y,y \star v] - \frac{1}{4}[y,v \star y]
\vspace{3mm}
\\
&& && -\frac{1}{4}[y,[y,v]]
\end{matrix}
\end{equation}
Notice how the parts of $R_y$ above correspond to previous cases. Take the first part alone. Now one has the case of abelian isotropy wrt the $\star$ algebra. Take the last part alone. Now one has the case of bi-invariant isotropy wrt the Lie algebra. By taking left-invariance, we see the interference between the two algebras in the intermediate terms.

The examples of left invariant isotropy illustrated here will be found in the case that the Lie bracket $[\cdot,\cdot]$ and operator $\star$ come together to form a Poisson algebra. See the definition below:

\begin{definition}
A ''Poisson algebra'' is a vector space $V$ over a field $\mathbb{F}$ ($\mathbb{R}$ in our case) equipped with two bilinear operators: $\star$ and $[\cdot,\cdot]$ which satisfy the following:
\begin{enumerate}
\item The operator $\star$ is associative.
\item The bracket constitutes a Lie algebra on $V$.
\item The two operators satisfy: $[x,y \star z] = [x,y] \star z + y \star [x,z]$ for all $x,y,z \in V$.
\end{enumerate}
That last relation is called the ''Leibniz identity''.
\end{definition}

\begin{remark}
In most definitions you will find for a Poisson algebra, the $\star$ operator is also commutative. We will not be assuming this. Such algebras are called ''noncommutative'' Poisson algebras. We will just call them ''Poisson algebras''. 
\end{remark}

Suppose then that $(\mathfrak{g},[\cdot,\cdot],\star)$ constitutes a Poisson algebra. Since $\star$ is associative, it induces its own Lie bracket $[\cdot,\cdot]_\star$ on $\mathfrak{g}$. Denote the native Lie bracket on $\mathfrak{g}$ by $[\cdot,\cdot]_\mathfrak{g}$. By the Leibniz identity, we have the following reductions: $[y \star y,v]_\mathfrak{g} = [y,v]_\mathfrak{g} \star y + y \star [y,v]_\mathfrak{g}$, $[y, y \star v]_\mathfrak{g} = y \star [y,v]_\mathfrak{g}$ and $[y,v \star y]_\mathfrak{g} = [y,v]_\mathfrak{g} \star y$. Applying all of this to the above expression for $R_y$ and simplifying gives the following formula:
\begin{equation}
R_y(v) = \frac{1}{4}[y,[y,v]_\star]_\star - \frac{1}{4}[y,[y,v]_\mathfrak{g}]_\mathfrak{g}
\end{equation}
We say that the Poisson algebra $(\mathfrak{g},[\cdot,\cdot]_\mathfrak{g},\star)$ has ''left invariant isotropy'' or is ''left invariant isotropic'' if this curvature operator $R_y(v)$ is isotropic. See that the $R_y(v)$ of the Poisson algebra $(\mathfrak{g},[\cdot,\cdot]_\mathfrak{g},\star)$ is the difference between the bi-invariant Riemann curvature operators belonging to the Lie algebras $(\mathfrak{g},[\cdot,\cdot]_\mathfrak{g})$ and $(\mathfrak{g},[\cdot,\cdot]_\star)$ respectively. A few immediate remarks:

\begin{remark}
The identity for $R_y(v)$ above suggests the following approach to finding Poisson algebras with left invariant isotropy: Take $\mathbb{R}^n$ and search for a pair of Lie algebras $\mathfrak{g},\mathfrak{h}$ on $\mathbb{R}^n$ which satisfy the following: (i) $\mathfrak{g}$ and $\mathfrak{h}$ are both bi-invariant isotropic. (ii) $\mathfrak{h}$ is induced by an associative operator $\star$ on $\mathbb{R}^n$. (iii) The operator $\star$ and the bracket $[\cdot,\cdot]_\mathfrak{g}$ satisfy the Leibniz identity. If we find such a pair of Lie algebras, then it must be that the Poisson algebra $(\mathfrak{g},[\cdot,\cdot]_\mathfrak{g},\star)$ is left invariant isotropic.
\end{remark}

Here are a few examples found by applying the procedure posed in Remark 72:

\begin{example}
We consider the two Lie algebras: $\mathfrak{g} := \mathfrak{g}_{3,3}$ and $\mathfrak{h} := \mathfrak{g}_{3,4}^{-1}$, following the Mubarakzyanov classification found in Example 36. Both are Lie algebras on $\mathbb{R}^3$. We fix a basis $\lbrace e_i \rbrace$ st $[\cdot,\cdot]_\mathfrak{g}$ is given by: $[e_1,e_2]_\mathfrak{g} = 2e_2$ and $[e_1,e_3]_\mathfrak{g} = 2e_3$, and $[\cdot,\cdot]_\mathfrak{h}$ is given by: $[e_1,e_2]_\mathfrak{h} = e_2$ and $[e_1,e_3]_\mathfrak{h} = -e_3$. As it turns out, $\mathfrak{h}$ is induced by the associative operator $\star$ given by: $x \star y = x^1y^1e_1 + x^1y^2e_2 + x^3y^1e_3$, st $[\cdot,\cdot]_\star = [\cdot,\cdot]_\mathfrak{h}$. See that $[x, y \star z]_\mathfrak{g} = 2(x^1y^1z^2 - x^2y^1z^1)e_2 + 2(x^1y^3z^1 - x^3y^1z^1)e_3 = y \star [x,z]_\mathfrak{g} + [x,y]_\mathfrak{g} \star z = [x,y]_\mathfrak{g} \star z + y \star [x,z]_\mathfrak{g}$ so $(\mathfrak{g},[\cdot,\cdot]_\mathfrak{g},\star)$ constitutes a Poisson algebra. This Poisson algebra must be left invariant isotropic since both $\mathfrak{g}$ and $\mathfrak{h}$ are already bi-invariant isotropic. A quick computation shows that $[y,[y,v]_\mathfrak{g}]_\mathfrak{g} = 4 \cdot [y,[y,v]_\star]_\star$ where $[y,[y,v]_\star]_\star = a(y,v)y - a(y,y)v$ with $a(y,v) = -y^1v^1$. And so, one has $R_y(v) = -\frac{3}{4}[y,[y,v]_\star]_\star = (\frac{3}{4}y^1v^1)y - (\frac{3}{4}y^1y^1)v$. This is clearly isotropic, confirming the anticipated result.
\end{example}

\begin{example}
Here is way to define a left invariant isotropic Poisson algebra on $\mathbb{R}^n$ for any $n \geq 3$. Take a nonzero linear functional $l : \mathbb{R}^n \rightarrow \mathbb{R}$. Use this to define the Lie bracket $[x,y]_\mathfrak{g} = l(x)y - l(y)x$ to give the Lie algebra $\mathfrak{g}$ on $\mathbb{R}^n$. Define the operator $\star$ on $\mathbb{R}^n$ with $x \star y = kl(x)y$ for any $k \in \mathbb{R}$. Clearly $\star$ is associative. Observe the following identities:
$$\
\begin{matrix}
[x,y \star z]_\mathfrak{g} = [x,kl(y)z]_\mathfrak{g} = kl(x)l(y)z - kl(y)l(z)x
\\
[x,y]_\mathfrak{g} \star z = kl(l(x)y - l(y)x)z = 0
\\
y \star [x,z]_\mathfrak{g} = kl(y)[x,z]_\mathfrak{g} = kl(y)l(x)z - kl(y)l(z)x
\end{matrix}
$$
As a result: $[x,y \star z]_\mathfrak{g} = [x,y]_\mathfrak{g} \star z + y \star [x,z]_\mathfrak{g}$, making $(\mathfrak{g},[\cdot,\cdot]_\mathfrak{g},\star)$ a Poisson algebra. Now, observe that $[x,y]_\star = x \star y - y \star x = kl(x)y - kl(y)x = k \cdot [x,y]_\mathfrak{g}$, meaning $[y,[y,v]_\star]_\star = k^2 \cdot [y,[y,v]_\mathfrak{g}]_\mathfrak{g}$. And so: $R_y(v) = \frac{k^2 - 1}{4}[y,[y,v]]_\mathfrak{g}$ which, by Example 40, must be isotropic.
\end{example}

Denote $\ad_y^\mathfrak{g}(v) = [y,v]_\mathfrak{g}$ and $\ad_y^\star(v) = [y,v]_\star$. This gives: $R_y(v) = \frac{1}{4}\ad_y^\star\ad_y^\star(v) - \frac{1}{4}\ad_y^\mathfrak{g}\ad_y^\mathfrak{g}(v)$. For brevity, denote $B_y(v) = 4 \cdot R_y(v) = \ad_y^\star\ad_y^\star(v) - \ad_y^\mathfrak{g}\ad_y^\mathfrak{g}(v)$. See that $R_y$ is isotropic iff $B_y$ is isotropic. However, when \textit{is} $ B_y$ isotropic? This is given by the following result:

\begin{lemma}
$B_y(v) = \ad_y^\star\ad_y^\star(v) - \ad_y^\mathfrak{g}\ad_y^\mathfrak{g}(v)$ is isotropic iff $B_y(v) \in \spann(y,v)$ and 
\\
$(\ad_v^\mathfrak{g}\ad_y^\star - \ad_y^\mathfrak{g}\ad_v^\star)(\ad_y^\star(v)) = 0$ for all $y,v \in \mathfrak{g}$.
\end{lemma}

Compare this to Lemma 32 where we had: $\ad_y^2(v)$ isotropic iff $\ad_y^2(v) \in \spann(y,v)$. The isotropy criterion for the $B_y(v)$ of the Poisson algebra follows very closely, but requires a certain relation between the adjoint maps $\ad^\mathfrak{g}$ and $\ad^\star$. They must interfere in a certain way. We proceed now with the proof:

\begin{proof}
First suppose that $B_y(v)$ is isotropic. Observe that $(n-1) \cdot B(y) = \tr(B_y) = B_\star(y,y) - B_\mathfrak{g}(y,y)$ where $B_\star$ and $B_\mathfrak{g}$ are the Killing forms of their respective Lie algebras. Define $\beta(y,v) = B_\star(y,v) - B_\mathfrak{g}(y,v)$. One then has the following expression for $B_y$:
\begin{equation}
B_y(v) = -\frac{1}{n-1}\beta(y,v)y + \frac{1}{n-1}\beta(y,y)v
\end{equation}
Following in direct analogy to what was seen in the proof in Subsection 4.3. Now, it is obvious that $B_y(v) \in \spann(y,v)$. Note that $\beta(y,v)$ is a symmetric, bilinear form on $\mathfrak{g}$. For brevity, denote $a(y,v) := -\frac{1}{n-1}\beta(y,v)$ so one has: $B_y(v) = a(y,v)y - a(y,y)v$ and thus $B_v(y) = a(v,y)v - a(v,v)y$. This then means that:
\begin{equation*}
\begin{matrix}
\ad_y^\star\ad_y^\star(v) - \ad_y^\mathfrak{g}\ad_y^\mathfrak{g}(v) = a(y,v)y - a(y,y)v 
\\
\ad_v^\star\ad_v^\star(y) - \ad_v^\mathfrak{g}\ad_v^\mathfrak{g}(y) = a(v,y)v - a(v,v)y
\end{matrix}
\end{equation*}
Applying $\ad_v^\mathfrak{g}$ and $\ad_y^\mathfrak{g}$ to the top and bottom equation respectively gives:
\begin{equation*}
\begin{matrix}
\ad_v^\mathfrak{g}\ad_y^\star(\ad_y^\star(v)) - \ad_v^\mathfrak{g}\ad_y^\mathfrak{g}(\ad_y^\mathfrak{g}(v)) = -a(y,v)\ad_y^\mathfrak{g}(v)
\\
-\ad_y^\mathfrak{g}\ad_v^\star(\ad_y^\star(v)) + \ad_y^\mathfrak{g}\ad_v^\mathfrak{g}(\ad_y^\mathfrak{g}(v)) = a(v,y)\ad_y^\mathfrak{g}(v)
\end{matrix}
\end{equation*}
Which, when combined, becomes:
\begin{equation*}
(\ad_v^\mathfrak{g}\ad_y^\star - \ad_y^\mathfrak{g}\ad_v^\star)(\ad_y^\star(v)) + (\ad_y^\mathfrak{g}\ad_v^\mathfrak{g} - \ad_v^\mathfrak{g}\ad_y^\mathfrak{g})(\ad_y^\mathfrak{g}(v)) = (a(v,y) - a(y,v))\ad_y^\mathfrak{g}(v) = 0
\end{equation*}
Since $(\ad_y^\mathfrak{g}\ad_v^\mathfrak{g} - \ad_v^\mathfrak{g}\ad_y^\mathfrak{g})(\ad_y^\mathfrak{g}(v)) = \ad_{\ad_y^\mathfrak{g}(v)}^\mathfrak{g}(\ad_y^\mathfrak{g}(v)) = 0$, this leaves the desired relation:
\begin{equation}
(\ad_v^\mathfrak{g}\ad_y^\star - \ad_y^\mathfrak{g}\ad_v^\star)(\ad_y^\star(v)) = 0
\end{equation}
Proving the rightward implication. Now consider the leftward implication.

Suppose we have $B_y(v) \in \spann(y,v)$ and $(\ad_v^\mathfrak{g}\ad_y^\star - \ad_y^\mathfrak{g}\ad_v^\star)(\ad_y^\star(v)) = 0$ for all $y,v \in \mathfrak{g}$. Suppose $y \neq 0$ so $(y,v) \in \mathfrak{g}_0 \times \mathfrak{g}$ from this point onwards. In a manner identical to that seen in the proof of Lemma 32, one has some $a(\cdot,\cdot) : \mathfrak{g}_0 \times \mathfrak{g} \rightarrow \mathbb{R}$ st $B_y(v) = a(y,v)y - a(y,y)v$. Since $B_y(v+w) - B_y(v) - B_y(w) = (a(y,v+w) - a(y,v) - a(y,w))y = 0$, one has that $a(y,v)$ is linear wrt $v$. From this, it follows that $a(y,y) = -\frac{1}{n-1}\beta(y,y)$ with $\beta$ defined as before. In a closely analogous way, one shows that $a(y,v)$ is continuous on $\mathfrak{g}_0 \times \mathfrak{g}$. So what remains to be seen is whether $a(y,v) = a(v,y)$ for $(y,v) \in \mathfrak{g}_0 \times \mathfrak{g}_0$. This is where our second assumption comes into play. Take $(y,v)$ st they are linearly independent. There are four possible cases to consider:
\begin{equation*}
\begin{matrix}
\text{(i)} & : & \ad_y^\mathfrak{g}(v) = 0 \ , \ \ad_y^\star(v) = 0
&& 
\text{(ii)} & : & \ad_y^\mathfrak{g}(v) = 0 \ , \ \ad_y^\star(v) \neq 0
\vspace{3mm}
\\
\text{(iii)} & : & \ad_y^\mathfrak{g}(v) \neq 0 \ , \ \ad_y^\star(v) = 0
&&
\text{(iv)} & : & \ad_y^\mathfrak{g}(v) \neq 0 \ , \ \ad_y^\star(v) \neq 0
\end{matrix}
\end{equation*}
In cases (i), (ii) and (iii): The process of checking $a(y,v) = a(v,y)$ is identical to what is found in the proof of Lemma 32. So the only case worth being specific about is case (iv). In this case, we again have:
\begin{equation}
(\ad_v^\mathfrak{g}\ad_y^\star - \ad_y^\mathfrak{g}\ad_v^\star)(\ad_y^\star(v)) + (\ad_y^\mathfrak{g}\ad_v^\mathfrak{g} - \ad_v^\mathfrak{g}\ad_y^\mathfrak{g})(\ad_y^\mathfrak{g}(v)) = (a(v,y) - a(y,v))\ad_y^\mathfrak{g}(v)
\end{equation}
See that $(\ad_y^\mathfrak{g}\ad_v^\mathfrak{g} - \ad_v^\mathfrak{g}\ad_y^\mathfrak{g})(\ad_y^\mathfrak{g}(v)) = 0$ by reduction and $(\ad_v^\mathfrak{g}\ad_y^\star - \ad_y^\mathfrak{g}\ad_v^\star)(\ad_y^\star(v)) = 0$ by assumption. Since $\ad_y^\mathfrak{g}(v) \neq 0$, we then have $a(y,v) = a(v,y)$ for those linearly independent pairs of this case. Putting the cases together and applying continuity then gives the desired symmetry on all $\mathfrak{g}_0 \times \mathfrak{g}_0$ pairs.

With these properties confirmed, one takes the same motions as in the proof of Lemma 32 to show that $a(0,v) := 0$ continuously extends $a(y,v)$ from $\mathfrak{g}_0 \times \mathfrak{g}$ to $\mathfrak{g} \times \mathfrak{g}$ so that it is a symmetric, bilinear form on $\mathfrak{g}$ for which one has $a(y,y) = -\frac{1}{n-1}\beta(y,y)$ and thus $a(y,v) = -\frac{1}{n-1}\beta(y,v)$. This confirms that $B_y(v)$ is isotropic, as desired.
\end{proof}

\begin{remark}
A few words on the result. Without the additional supposition, the failure point of the left implication proof is precisely at the confirmation of $a(y,v) = a(v,y)$. It is for this reason that we have the additional supposition. It is not surprising that the supposition is necessary. In a Poisson algebra $(\mathfrak{g},[\cdot,\cdot]_\mathfrak{g},\star)$, one has the following commutator between the adjoint operators: $\ad_z^\star\ad_y^\mathfrak{g}(x) - \ad_y^\mathfrak{g}\ad_z^\star(x) = \ad_x^\star\ad_y^\mathfrak{g}(z)$ for all $x,y,z \in \mathfrak{g}$. Notice how the $x$ changes placement between the left and right hand sides. This is why we cannot natively reduce $(\ad_v^\mathfrak{g}\ad_y^\star - \ad_y^\mathfrak{g}\ad_v^\star)(\ad_y^\star(v)) = 0$ and must rely on the assumption that it already is reduced. That this reduction is possible characterizes left invariant isotropy for the Poisson algebra. The required span inclusion is expected from the influence of the Lie brackets. But that one requires $(\ad_v^\mathfrak{g}\ad_y^\star - \ad_y^\mathfrak{g}\ad_v^\star)(\ad_y^\star(v)) = 0$? That is \textit{particularly} Poisson. 
\end{remark}

With this lemma, we have proved the following theorem:

\begin{theorem}
A Poisson algebra $(\mathfrak{g},[\cdot,\cdot]_\mathfrak{g},\star)$ is left invariant isotropic iff its $R_y$ satisfies $R_y(v) \in \spann(y,v)$ and its $\ad^\mathfrak{g},\ad^\star$ satisfy $(\ad_v^\mathfrak{g}\ad_y^\star - \ad_y^\mathfrak{g}\ad_v^\star)(\ad_y^\star(v)) = 0$ for all $y,v \in \mathfrak{g}$.
\end{theorem}

In summary, we have deduced the following: Suppose $\mathbb{G}$ on $G$ is a left invariant spray whose spray vector field $\eta(y)$ is induced by an operator $\star$ on $\mathfrak{g} = T_eG$ st $(\mathfrak{g},[\cdot,\cdot]_\mathfrak{g},\star)$ is a Poisson algebra. Then $\mathbb{G}$ has isotropic curvature iff $R_y(v)$ satisfies the criteria of Theorem 77 above. We have thus found an entire class of examples of isotropic curvature for left invariant sprays.

Now, consider the criteria posed in the theorem above. We make no assertion that either $(\mathfrak{g},[\cdot,\cdot]_\mathfrak{g})$ or $(\mathfrak{g},[\cdot,\cdot]_\star)$ are bi-invariant isotropic Lie algebras. So, it might occur to you to look for examples of left invariant isotropic Poisson algebras where at least one of those Lie algebras are not bi-invariant isotropic. In doing so, you'll encounter a roadblock posed by the following result:

\begin{theorem}
Take $(\mathfrak{g},[\cdot,\cdot]_\mathfrak{g},\star)$ to be a Poisson algebra which induces the Lie algebras $(\mathfrak{g},[\cdot,\cdot]_\mathfrak{g})$ and $(\mathfrak{g},[\cdot,\cdot]_\star)$. If the Poisson algebra is left invariant isotropic and its $R_y(v) \not \equiv 0$ then both of its induced Lie algebras must be bi-invariant isotropic. 
\end{theorem}

\begin{remark}
The above theorem points out that the technique of Remark 72 for finding left invariant isotropy in Poisson algebras is not only sufficient but necessary, should we want nontrivial isotropy.  
\end{remark}

To prove this result, we first need the following lemmas:

\begin{lemma}
Take $R_y$ to be the Riemann curvature operator of a left invariant isotropic Poisson algebra $(\mathfrak{g},[\cdot,\cdot]_\mathfrak{g},\star)$. Suppose $R_y \not \equiv 0$. If $F : \mathfrak{g}_0 \rightarrow \mathfrak{g}$ is a map st $R_y(F(y)) \equiv 0$, then $F(y) \in \langle y \rangle$ almost everywhere.  
\end{lemma}

\begin{proof}
Since the Poisson algebra is left invariant isotropic, we know that $R_y(v) = \frac{1}{4}a(y,v)y - \frac{1}{4}a(y,y)v$. Since $R_y(F(y)) \equiv 0$, we know that $a(y,y)F(y) = a(y,F(y))y$. Because $R_y \not \equiv 0$, it must be that $\lbrace a(y,y) \neq 0 \rbrace$ is nonempty. For each $y \in \lbrace a(y,y) \neq 0 \rbrace$, we have $F(y) = \frac{a(y,F(y))}{a(y,y)}y$ and thus $F(y) \in \langle y \rangle$. Since $a(y,v)$ is a nontrivial symmetric bilinear form, $a(y,y)$ must be a nontrivial quadratic polynomial. Its zero set $\lbrace a(y,y) = 0 \rbrace$ must then be measure zero on $\mathfrak{g}$, thereby making $\lbrace a(y,y) \neq 0 \rbrace$ a dense set. Therefore $F(y) \in \langle y \rangle$ almost everywhere.
\end{proof}

\begin{lemma}
Equip $\mathbb{R}^n$ with two associative bilinear operators $\star$ and $\ast$. This gives the Lie brackets $[y,v]_\star = y \star v - v \star y$ and $[y,v]_\ast = y \ast v - v \ast y$. Suppose that $\ast$ is given wrt a linear functional $l : \mathbb{R}^n \rightarrow \mathbb{R}$ st $x \ast y = l(x)y$. If one has $y \star y = l(y)y$ then $[y,[y,v]_\star]_\star = l(y)l(y)v - l(v)l(y)y = [y,[y,v]_\ast]_\ast$. 
\end{lemma}

\begin{proof}
Knowing that $y \star y = l(y)y$ where $l(y)$ is a linear functional then gives $y \star v + v \star y = l(y)v + l(v)y$. Now, observe that $[y,[y,v]_\star]_\star = y \star y \star v - y \star v \star y - y \star v \star y + v \star y \star y$. Computations then show that $y \star y \star v + v \star y \star y = l(y \star y)v + l(v)y \star y = l(y)l(y)v + l(v)l(y)y$ and $y \star v \star y = l(y)v \star y + l(v)y \star y - v \star y \star y = l(y)v \star y + l(v)l(y)y - l(y)v \star y = l(v)l(y)y$. Putting these together results in $[y,[y,v]_\star]_\star = (y \star y \star v + v \star y \star y) - 2y \star v \star y = l(y)l(y)v + l(v)l(y)y - 2l(v)l(y)y = l(y)l(y)v - l(v)l(y)y = [y,[y,v]_\ast]_\ast$. 
\end{proof}

We are now equipped to prove Theorem 78 as so:

\begin{proof}
One has $R_y(v) = R_y^\star(v) - R_y^\mathfrak{g}(v)$ where $R_y^\star(v) = \frac{1}{4}[y,[y,v]_\star]_\star$ and $R_y^\mathfrak{g}(v) = \frac{1}{4}[y,[y,v]_\mathfrak{g}]_\mathfrak{g}$. For any $y \in \mathfrak{g}$, consider $y \star y$. Observe that $[y,y \star y]_\star = y \star y \star y - y \star y \star y = 0$ and $[y,y \star y]_\mathfrak{g} = [y,y]_\mathfrak{g} \star y + y \star [y,y]_\mathfrak{g} = 0 + 0 = 0$. So one then has $R_y(y \star y) \equiv 0$. 

We want to say that $y \star y \in \langle y \rangle$ for all $y \in \mathfrak{g}$. Clearly this is true when $y = 0$. Consider then $y \neq 0$. Setting $F(y) = y \star y$ and invoking Lemma 80, we find that $y \star y \in \langle y \rangle$ for almost all $y \neq 0$. We extend this to all $y \neq 0$ with the following construction: Define $A : \mathfrak{g}_0 \rightarrow \bigwedge^2\mathfrak{g} : y \mapsto y \wedge (y \star y)$. See that $A(y) = 0$ iff $y \star y \in \langle y \rangle$. See also that it is continuous. Our previous statements set $A(y) = 0$ on a dense set. Continuity forces $A \equiv 0$ everywhere. And so $y \star y \in \langle y \rangle$ for all $y \in \mathfrak{g}$.

As a result of this, per each $y$ we must have a scalar $l(y)$ st $y \star y = l(y)y$. Fix a basis $\lbrace e_i \rbrace$ for $\mathfrak{g}$. Wrt this basis, we have $y \star y = c_{ij}^ky^iy^je_k = l(y)y^ke_k$. Take those $y \in \lbrace y^k \neq 0 \rbrace$. Over there, we have $l(y) = \sum_{i,j} c_{ij}^k\frac{y^iy^j}{y^k}$ which is clearly continuous on $\lbrace y^k \neq 0 \rbrace$. Since $\bigcup_k \lbrace y^k \neq 0 \rbrace$ gives an open cover of $\mathfrak{g}_0$, we then have $l(y)$ continuous on $\mathfrak{g}_0$. Next observe that for $k \neq 0$ and $y \in \mathfrak{g}_0$ we have $l(ky)ky = ky \star ky = k^2y \star y = k^2l(y)y$. This implies that $l(ky) = kl(y)$. Now, to extend $l$ from $\mathfrak{g}_0$ to $\mathfrak{g}$, we set $l(0) := 0$. Take some $\mathfrak{g}_0$ sequence $y_n \rightarrow 0$. Denote $y_n = \vert\vert y_n\vert\vert\hat{y}_n$. We then have $\vert l(y_n)\vert = \vert\vert y_n\vert\vert \cdot \vert l(\hat{y}_n)\vert \leq M \cdot \vert\vert y_n\vert\vert \rightarrow 0^+$ where $M$ is the maximum of $\vert l\vert$ on $S^{n-1} \subseteq \mathfrak{g}$. This means that our extension to 0 is continuous and thus $l(y)$ is continuous on $\mathfrak{g}$. Now, consider again the form $l(y) = \sum_{i,j} c_{ij}^k\frac{y^iy^j}{y^k}$ we had over $\lbrace y^k \neq 0 \rbrace$. Define $g_k(y) = \sum_{j \neq k} (c_{jk}^k + c_{kj}^k)y^j + c_{kk}^ky^k$ and $h_k(y) = \sum_{i,j \neq k} c_{ij}^ky^iy^j$. This then makes $l(y) = g_k(y) + \frac{h_k(y)}{y^k}$. See that $h_k(y) = (l(y) - g_k(y))y^k$. Since $\lbrace y^k \neq 0 \rbrace$ is dense and both sides are continuous, this equality holds for all $\mathfrak{g}$. That it does implies that $h_k(y) = 0$ when $y^k = 0$. However, since $h_k(y)$ depends only on $y^i$ for $i \neq k$, this implies that $h_k(y) \equiv 0$. So we must have $h_k(y) \equiv 0$ on $\lbrace y^k \neq 0 \rbrace$. Therefore $l(y) = g_k(y)$ for such $y$. By the same density and continuity argument as before, this equality holds on all of $\mathfrak{g}$, making $l(y)$ a linear functional.

Knowing this allows us to invoke Lemma 81, which confirms that the Lie algebra $(\mathfrak{g},[\cdot,\cdot]_\star)$ must be bi-invariant isotropic. Now, earlier we had $R_y(v) = R_y^\star(v) - R_y^\mathfrak{g}$. Denote $B_\star$ and $B_\mathfrak{g}$ to be the Killing forms of $(\mathfrak{g},[\cdot,\cdot]_\star)$ and $(\mathfrak{g},[\cdot,\cdot]_\mathfrak{g})$ respectively. When we wrote $R_y(v) = \frac{1}{4}a(y,v)y - \frac{1}{4}a(y,y)v$, we implicitly had $a(y,v) = -\frac{1}{n-1}(B_\star(y,v) - B_\mathfrak{g}(y,v))$. When we write $R_y^\star(v) = \frac{1}{4}a_\star(y,v)y - \frac{1}{4}a_\star(y,y)v$ as a result of the above, it is implied that $a_\star(y,v) = -\frac{1}{n-1}B_\star(y,v)$. Therefore, we when write $R_y^\mathfrak{g}(v) = R_y^\star(v) - R_y(v)$, we must have $R_y^\mathfrak{g}(v) = \frac{1}{4}(a_\star(y,v) - a(y,v))y - \frac{1}{4}(a_\star(y,y) - a(y,y))v = \frac{1}{4}a_\mathfrak{g}(y,v)y - \frac{1}{4}a_\mathfrak{g}(y,y)v$ where $a_\mathfrak{g}(y,v) = -\frac{1}{n-1}B_\mathfrak{g}(y,v)$. This instantly makes $(\mathfrak{g},[\cdot,\cdot]_\mathfrak{g})$ bi-invariant isotropic as well.
\end{proof}

\end{document}